\documentclass[11pt]{amsart}

\usepackage[T1]{fontenc}
\usepackage{lmodern}
\usepackage{amsmath,amsthm,amssymb,mathtools}
\usepackage[dvipsnames]{xcolor}
\usepackage[hyphens]{url}
\usepackage[pagebackref,linktocpage=true,colorlinks=true,
linkcolor=NavyBlue,citecolor=BrickRed,urlcolor=RoyalBlue]{hyperref}
\usepackage[msc-links,abbrev]{amsrefs}

\newtheorem{theorem}{Theorem}[section]
\newtheorem{lemma}[theorem]{Lemma}
\newtheorem{proposition}[theorem]{Proposition}
\newtheorem{corollary}[theorem]{Corollary}
\theoremstyle{definition}
\newtheorem{note}[theorem]{Note}

\newcommand{\C}{\mathcal{C}}
\newcommand{\R}{\mathbf{R}}
\newcommand{\CC}{\mathbf{C}}
\renewcommand{\S}{\mathbf{S}}
\newcommand{\G}{\mathcal{G}}
\newcommand{\Rm}{\mathcal{R}}
\newcommand{\Ou}{\mathcal{O}}
\newcommand{\ave}{\operatorname{Ave}}
\newcommand{\detT}{\operatorname{det}_\Theta}
\newcommand{\F}{\mathcal{F}}

\newcommand{\ol}{\overline}
\renewcommand{\epsilon}{\varepsilon}
\DeclareMathOperator{\tr}{tr}
\DeclareMathOperator{\Pf}{Pf}
\DeclareMathOperator{\Sym}{Sym}
\DeclareMathOperator{\dist}{dist}
\DeclareMathOperator{\dvol}{dvol}
\DeclareMathOperator{\re}{Re}
\DeclareMathOperator{\sgn}{sgn}

\title[Total curvature in Cartan--Hadamard manifolds]{Total curvature, Thom forms, and the ABP method\\in Cartan--Hadamard manifolds}

\author{Mohammad Ghomi}
\address{School of Mathematics, Georgia Institute of Technology,
Atlanta, GA 30332}
\email{ghomi@math.gatech.edu}
\urladdr{https://ghomi.math.gatech.edu}

\author{John Ioannis Stavroulakis}
\address{School of Mathematics, Georgia Institute of Technology,
Atlanta, GA 30332}
\email{jstavroulakis3@gatech.edu}

\date{\today \, (Last Typeset).}
\subjclass{Primary 53C20, 53C42; Secondary 58A10, 35B50.}

\keywords{Cartan--Hadamard manifold, total curvature conjecture,
isoperimetric inequality, Thom form, ABP method,
calibration, cosectional curvature, symmetric space, Weyl law.}

\begin{document}

\vspace*{-0.25in}

\begin{abstract}
We show that the total Gauss--Kronecker curvature of a 
convex hypersurface $\Gamma$ in a Cartan--Hadamard manifold $M^n$ is not less
than the volume of the sphere $\S^{n-1}$, when
$n=4$, or $M$ is symmetric, locally conformally flat, or has
sufficiently pinched curvature. The last three cases extend to
products of these spaces. Equality holds precisely when the convex
body bounded by $\Gamma$ is flat. The proof adapts the
Alexandrov--Bakelman--Pucci (ABP) method to $M$, using a Thom form on the
tangent bundle of $M$ as a calibration for the subgradient graphs
of convex functions. The same approach yields a sharp
form of the ABP
estimate  in dimensions $n\leq 4$
and in symmetric spaces of complex type, which gives new proofs of
the isoperimetric inequality in these spaces via Cabr\'e's method.
\end{abstract}

\maketitle

\section{Introduction}

A \emph{Cartan--Hadamard manifold} $M^n$ is a complete simply
connected Riemannian manifold with sectional curvature $K\leq0$.
A \emph{convex hypersurface} $\Gamma\subset M$ is the boundary of a
compact convex set with interior points. If $\Gamma$ is $\C^{1,1}$,
then its \emph{total curvature} is given by
$\G(\Gamma)\coloneqq\int_\Gamma GK$, where $GK$ is the
Gauss--Kronecker curvature of $\Gamma$.  The
\emph{total curvature conjecture}
\cite{ballmann-gromov-schroeder1985}*{p.~66}, \cite{willmore-saleemi1966}
states that
\begin{equation}\label{eq:tcc}
\G(\Gamma)\geq|\S^{n-1}|,
\end{equation}
where $|\S^{n-1}|$ is the volume of the unit sphere in Euclidean
space $\R^n$.
For $n=2$, $3$, \eqref{eq:tcc} follows quickly from the
Gauss--Bonnet theorem \cite{kleiner1992}. For $n\geq4$, it had been known
when $\Gamma$ is a geodesic sphere \cite{ghomi-spruck2022-isoperimetric}, $M$ is
hyperbolic \cite{borbely2002}, $K$ is constant
near $\Gamma$ 
\cite{ghomi-stavroulakis2026-convex}, or satisfies
certain nullity or pinching conditions
\cite{ghomi2026-nullity,ghomi2026-pinched}.

\begin{theorem}\label{thm:main}
Let $M^n$ be a Cartan--Hadamard manifold, and $\Gamma\subset M$ be a
convex hypersurface. Then \eqref{eq:tcc} holds in
each of the following cases:
\begin{enumerate}
\item[(i)] $n=4$,
\item[(ii)] $M$ is locally conformally flat,
\item[(iii)] $K_{\max}(p)\leq\frac{n-2}{n+1}K_{\min}(p)$ for every $p\in M$,
\item[(iv)] $M$ is symmetric.
\end{enumerate}
Furthermore, \eqref{eq:tcc} holds when $M$ is a product
of Cartan--Hadamard manifolds each of which satisfies (ii), (iii),
or (iv), or has dimension at most $3$. In all these cases,
equality holds in \eqref{eq:tcc} if and only if $K\equiv0$ on the
convex body bounded by $\Gamma$.
\end{theorem}

For a general convex hypersurface, $\G(\Gamma)$ is
the limit of the total curvature of the outer parallel
hypersurfaces of $\Gamma$, which are $\C^{1,1}$
\cite{ghomi2026-continuity}.
Case (i) establishes the total curvature conjecture in dimension
four. Case (ii) includes rotationally symmetric manifolds, where
\eqref{eq:tcc} had been known when $\Gamma$ encloses the center of
symmetry \cite{borbely2001}.
 For $n=4$, $5$, \eqref{eq:tcc} had been established in
\cite{ghomi2026-pinched} under stronger pinching conditions than in
case (iii). A nonsharp estimate in case (iv) was obtained in
\cite{li-lin-xu2025}.
The inequality \eqref{eq:tcc} implies the Cartan--Hadamard
conjecture \cite{kleiner1992,ghomi-spruck2022-isoperimetric} on the extension of
the Euclidean isoperimetric inequality to Cartan--Hadamard
manifolds \cite{aubin1975,gromov1999,burago-zalgaller1988}.
This conjecture, which had been known for $n\leq4$
\cite{weil1926,kleiner1992,croke1984}, has recently been
established by other methods for $n\leq9$
\cite{chen-ghomi-wang2026-five,chen-ghomi-wang2026-general}, and in all
dimensions
\cite{openai2026a,openai2026b,lytchak2026,agnoletto-dasilva-nardulli-resende2026}.
The total curvature conjecture, however, remains open for
$n\geq5$.

The methods we develop to prove Theorem \ref{thm:main} also yield an Alexandrov--Bakelman--Pucci (ABP) estimate with
the sharp Euclidean constant on bounded open sets in Cartan--Hadamard manifolds of dimension at
most four, and in symmetric spaces of complex type
(Theorem~\ref{thm:abp}). 

\subsection{Outline of the proof}
The main idea for the proof of Theorem~\ref{thm:main} comes from the Euclidean case.
In $\R^n$, \eqref{eq:tcc} follows from the fact that the Gauss map
$\nu\colon\Gamma\to\S^{n-1}$ is onto, since $GK$ is the Jacobian of
$\nu$. In $M$, $\nu$ maps $\Gamma$ into the unit tangent bundle of
$M$, and $GK$ is its Jacobian with respect to a form on this
bundle \cite{ghomi2026-continuity}*{Sec.~2}.
If this form were closed, then its integral over the image of
$\nu$ would not depend on $\Gamma$, by Stokes' theorem, as is the
case in $\R^n$, and shrinking $\Gamma$ to a geodesic sphere would yield \eqref{eq:tcc}. But it is not closed in general, as $\G(\Gamma)$ is not constant. Instead, we compare it with
a closed form, whose integral accounts for the right hand side of
\eqref{eq:tcc}. 

More precisely, we construct a
\emph{Thom form} $\Theta$ on the
tangent bundle $TM$, i.e., a closed $n$-form whose integral
over each fibre is one \cite{mathai-quillen1986}.
Let $u$ be a $\C^2$ function on $M$ with gradient $\nabla u$ and Hessian $\nabla^2 u$.
Then the pullback 
\begin{equation}\label{eq:pullback}
(\nabla u)^*\Theta=f\big(|\nabla u|^2/2\big)\,\detT(\nabla^2u)\dvol_M,
\end{equation}
where $f\geq0$ is a function on $[0,\infty)$, and $\detT$ is a
polynomial whose terms of highest degree form the determinant. If $u$ is a large multiple of the squared distance
function of the convex body $\Omega$ bounded by $\Gamma$, then the integral of
\eqref{eq:pullback} over a ball which contains $\Omega$ is close
to one, while the integral of
$f(|\nabla u|^2/2)\det(\nabla^2u)$ is close to
$\G(\Gamma)/|\S^{n-1}|$. 

So \eqref{eq:tcc} would follow from \eqref{eq:pullback} if
$\detT(\nabla^2u)\leq\det(\nabla^2u)$, as is the case in $\R^n$,
where $\detT=\det$. In
general, however, this inequality may fail.
To overcome this problem, we let $u$ be the limit of these
functions, which is $0$ on $\Omega$ and $+\infty$ outside, and
take the upper envelope of functions
below $u$ which are locally maxima of smooth functions whose
Hessians lie in a region where $0<\detT\leq\det$. This step is
modeled on the ABP method
\cite{gilbarg-trudinger2001,brendle2026}.
In $\R^n$, this method  measures
the image of the gradient of the envelope.
On manifolds of nonnegative sectional
curvature, Cabr\'e \cite{cabre1997} measured instead the image of
the map $p\mapsto\exp_p(\nabla u(p))$ in $M$. When $K\leq0$,
 the Jacobian of this map is too large for a sharp
estimate. So we integrate $\Theta$ over the
subgradient graph of the envelope,
which lies in $TM$.

Thus $\Theta$ plays a role analogous to that of a
calibration in the sense of Harvey and Lawson
\cite{harvey-lawson1982}. It is closed, and we compare its
integral over this graph with the integral of the vertical
volume form, weighted by $f$, over the subgradient graph of $u$, which is $\G(\Gamma)/|\S^{n-1}|$.
Off the contact set the envelope cannot be
touched from below by a smooth function whose Hessian
lies in this region.
This forces $\Theta\leq0$ there, provided that
contracting the horizontal components of the tangent
vectors of the graph does not decrease $\Theta$.
So the proof of Theorem~\ref{thm:main} reduces to
constructing forms $\Theta$ with this property.

\subsection{Organization of the paper}
In Section~\ref{sec:thom} we construct $\Theta$ from the forms in
Chern's proof of the Gauss--Bonnet theorem. In Section~\ref{sec:subgradient} we study the
subgradient graphs of convex functions, over which we integrate
$\Theta$. In Section~\ref{sec:comparison} we reduce
\eqref{eq:tcc} to three conditions on $\Theta$
(Theorem~\ref{thm:reduction}) by constructing the envelope
of the indicator function of $\Omega$, as described above, and
comparing the subgradient graphs of the two. In
Section~\ref{sec:four} we verify these conditions in dimension
four, using a form $\Theta$ with compact support in the fibres
of $TM$. This yields case (i) of Theorem~\ref{thm:main}.

In Section~\ref{sec:criterion} we verify the conditions when $M$ has
nonpositive cosectional curvature in the sense of Petrunin
\cite{petrunin2022b} (Theorem~\ref{thm:criterion}). Here we use
hyperbolic polynomials in the sense of G\aa rding
\cite{garding1959}. In Section~\ref{sec:pinched} we show that this yields cases (ii) and (iii). In Section~\ref{sec:symmetric} we construct a Thom form
on each symmetric space of complex type by pulling back a
holomorphic volume form from the complexification of its tangent
space at a point. Combining this form with the
one in Section~\ref{sec:thom}, and passing to totally geodesic
submanifolds, yields case (iv) and the claim for
products. 

In
Section~\ref{sec:appendix} we prove the sharp ABP estimate. The
same argument yields a new proof of the Cartan--Hadamard conjecture, for the spaces in Theorem~\ref{thm:abp}, via Cabr\'{e}'s approach \cite{cabre2008}.
Furthermore, in any Cartan--Hadamard manifold the sharp ABP estimate
implies \eqref{eq:tcc} (Note~\ref{note:abp}).
In Appendix~\ref{sec:holomorphic} we give another proof of
the sharp ABP estimate in symmetric spaces of complex type, and hence of
\eqref{eq:tcc} in symmetric spaces, via holomorphic extensions of
eigenfunctions of the Laplacian on compact Lie groups, whose number
is given asymptotically by Weyl's law.

\section{Thom Forms}\label{sec:thom}

We start by constructing the Thom forms $\Theta$,  and establish their basic properties
(Proposition~\ref{prop:thom}). They extend, from the unit sphere
bundle of $M$ to $TM$, the forms of Chern
\cite{chern1944,chern1945}, which we used earlier to establish
\eqref{eq:tcc} under other special cases
\cite{ghomi2026-nullity,ghomi2026-pinched}. Chern's forms may be
integrated only over the unit normals of $\Gamma$. Since $\Theta$
is closed on all of $TM$, it may be integrated over the graph of
the gradient of any function, as the ABP method requires.

Throughout, $M$ denotes a Cartan--Hadamard $n$-manifold
with metric $\langle\cdot,\cdot\rangle$, connection $\nabla$, and
sectional curvature $K$, and $\Omega$ denotes the convex body
bounded by a convex hypersurface $\Gamma\subset M$. Let
$
R(X,Y)Z\coloneqq\nabla_X\nabla_YZ-\nabla_Y\nabla_XZ-\nabla_{[X,Y]}Z
$
be the curvature tensor of $M$, and $\Rm$ be the
curvature operator, i.e., the bilinear form on
$\Lambda^2T_pM$ given by
$
\Rm(X\wedge Y,Z\wedge W)\coloneqq\langle R(X,Y)W,Z\rangle.
$
In particular $\Rm(X\wedge Y,X\wedge Y)=K(X,Y)$ for
orthonormal vectors $X$, $Y$.
If $\Gamma$ is $\C^{1,1}$, let $\nu$
be its outward unit normal. Then
$S\coloneqq\nabla\nu$, which is defined almost everywhere, is the
\emph{shape operator}, and 
$
GK\coloneqq\det S
$ 
is the
\emph{Gauss--Kronecker curvature} of $\Gamma$.

We fix an orientation on $M$. Let
$\pi\colon TM\to M$ be the projection, $e_i$ be a local oriented
orthonormal frame on $M$, and $v_i$ be the corresponding fibre
coordinates on $TM$, i.e., $v=\sum_iv_ie_i$ for $v\in T_pM$.
Furthermore, let $\omega_{ij}$ be the connection forms of $e_i$,
given by $\nabla e_j=\sum_i\omega_{ij}e_i$, and set
$\theta_i\coloneqq dv_i+\sum_j\omega_{ij}v_j$, where forms on $M$
are pulled back to $TM$ via $\pi$. For a tangent vector $\xi$
of $TM$ at $(p,v)$, we call $d\pi(\xi)$ and
$\theta(\xi)\coloneqq\sum_i\theta_i(\xi)e_i$, which are
elements of $T_pM$, the \emph{horizontal} and
\emph{vertical components} of $\xi$ respectively.

\subsection{Construction of \texorpdfstring{$\Theta$}{Theta}}
We combine Chern's forms with coefficients determined by a
weight function $f$.
Set
$
\Omega_{ij}\coloneqq\langle R(\cdot,\cdot)e_j,e_i\rangle,
$
and, for $0\leq k\leq n/2$,
\begin{equation}\label{eq:W}
W_k\coloneqq\frac{1}{2^kk!\,(n-2k)!}\sum_\sigma\sgn(\sigma)\,
\Omega_{\sigma(1)\sigma(2)}\wedge\dots\wedge
\Omega_{\sigma(2k-1)\sigma(2k)}\wedge
\theta_{\sigma(2k+1)}\wedge\dots\wedge\theta_{\sigma(n)},
\end{equation}
where $\sigma$ ranges over the permutations of $1,\dots,n$. We say that the
indices $i$, $j$ of each factor $\Omega_{ij}$ of a term are
\emph{paired}, and the other indices are \emph{unpaired}. In
particular $W_0=\theta_1\wedge\dots\wedge\theta_n$.
The sum \eqref{eq:W} is independent of the choice of $e_i$.
With $\delta_r(p,v)\coloneqq(p,rv)$, $r>0$,
we have $\delta_r^*W_k=r^{n-2k}W_k$.
The forms $W_k$ are the
homogeneous extensions to $TM$ of the forms which Chern
introduced  in his proof of
the Gauss--Bonnet theorem \cite{chern1944}*{(15), (16)}.
Let the \emph{weight} $f\geq0$ be a continuous nonincreasing
function on $[0,\infty)$ with
\begin{equation}\label{eq:normalization}
|\S^{n-1}|\int_0^\infty f\big(r^2/2\big)\,r^{n-1}\,dr=1,
\end{equation}
i.e., $f(|v|^2/2)$ has integral one on each fibre of $TM$. Set
$
f_0\coloneqq f,
$
$
f_k(s)\coloneqq\int_s^\infty f_{k-1}(t)\,dt
$ for $1\leq k\leq n/2$,
which is finite by \eqref{eq:normalization}.
Set $W_k\coloneqq0$ for $2k>n$, and
\begin{equation}\label{eq:Theta}
\Theta\coloneqq\sum_{0\leq k\leq n/2}f_k(s)\,W_k,
\qquad s\coloneqq|v|^2/2.
\end{equation}
Since $f$ is only continuous, $\Theta$ need not be smooth. We
say that a continuous form is \emph{closed} if it is the locally
uniform limit of a sequence of smooth closed forms.

For the \emph{Gaussian
weight} $f(s)\coloneqq(2\pi)^{-n/2}e^{-s}$, $f(s)$ is the
standard Gaussian density on $T_pM$, and $f_k=f$. In this case,
$\Theta$ is the
Thom form of Mathai and Quillen \cite{mathai-quillen1986},
cf.~\cite{getzler1991}*{Prop.~1.3}. For even $n$ and
$f(s)\coloneqq c\,(1+2s/a^2)^{-(n+1)/2}$, where $a>0$ and $c$ is
determined by \eqref{eq:normalization}, $\Theta$ is the Thom form
of Harvey and Lawson \cite{harvey-lawson1993}*{Chap.~IV}.
For every weight, the restriction of $\Theta$ to the zero section of $TM$ is the
integrand of the Chern--Gauss--Bonnet theorem
\cite{chern1944,chern1945}. 

Throughout the paper $\Theta$ denotes the form \eqref{eq:Theta},
unless noted otherwise. In Section~\ref{sec:symmetric}
we will need more general forms, where the $W_k$ in
\eqref{eq:Theta} are replaced by smooth $n$-forms on $TM$, with
$W_k=0$ for $2k>n$, such that
\begin{equation}\label{eq:dW}
dW_k=ds\wedge W_{k+1},\qquad ds\wedge W_0=0,\qquad
\delta_r^*W_k=r^{n-2k}W_k,
\end{equation}
and $W_0$ coincides with $\theta_1\wedge\dots\wedge\theta_n$ on
tangent vectors of $TM$ with vanishing horizontal components.
Apart from Lemma~\ref{lem:body}, our results
in Sections~\ref{sec:thom}--\ref{sec:comparison} use only these
properties.

\subsection{Properties of \texorpdfstring{$\Theta$}{Theta}}
We now show that $\Theta$ is closed, and that on graphs of
gradients it is given by a polynomial in the Hessian which
generalizes the determinant.
At $(p,v)\in TM$, write $\Theta(V,W)$ for the value of $\Theta$
on $n$ tangent vectors whose horizontal and vertical components
are the columns of $V$ and $W$ respectively, in the frame $e_i$.
Let $\Sym(n)$ be the space of symmetric $n\times n$ matrices, and
$I\in\Sym(n)$ be the identity. We identify a symmetric operator $H$
on $T_pM$ with its matrix in $\Sym(n)$, and with the bilinear form
$\langle H\cdot,\cdot\rangle$. A polynomial on $\Sym(n)$ is a
real polynomial in the entries of the matrix.  We define
\begin{equation}\label{eq:P}
\detT(H)\coloneqq\frac{\Theta(I,H)}{f(s)}
\qquad\text{when}\qquad f(s)>0,
\end{equation}
where $s=|v|^2/2$ as in \eqref{eq:Theta}, and
$\detT(H)\coloneqq W_0(I,H)$ when $f(s)=0$, which is $\det H$
for the forms \eqref{eq:W}.
If $u$ is a $\C^2$ function with $\nabla u(p)=v$ and
$\nabla^2u(p)=H$, then the columns of $(I,H)$ span the tangent
space of the graph of $\nabla u$ at $(p,v)$. So $\detT(H)$ 
generalizes the Jacobian $\det\nabla^2u(p)$ of $\nabla u$:
$\detT$ has leading term $\det$ (Proposition~\ref{prop:thom}),
and $\detT=\det$ when $M=\R^n$. A function $P$ on $\Sym(n)$
is \emph{affine in rank-one directions} if $P(H+tB)$ is affine
in $t$ for all $H$, $B\in\Sym(n)$ with
$\operatorname{rank} B=1$.

\begin{proposition}\label{prop:thom}
The form $\Theta$ is a Thom form. At each point
$(p,v)\in TM$, $\Theta(0,W)=f(s)\det W$ for all $n\times n$
matrices $W$, and
\begin{equation}\label{eq:regular}
\Theta(V,W)=f(s)\,\detT(WV^{-1})\det V,
\end{equation}
for all $n\times n$ matrices $V$, $W$ such that $V$ is
invertible and $WV^{-1}\in\Sym(n)$. In particular,
\eqref{eq:pullback} holds for every $\C^2$ function $u$ on $M$.
Furthermore, $\detT$
is a polynomial on $\Sym(n)$ which is affine in rank-one
directions and has leading term $\det$, and its coefficients
depend continuously on $(p,v)$.
\end{proposition}
\begin{proof}
First we check that the forms \eqref{eq:W} satisfy the first two
identities in \eqref{eq:dW}; the other properties were observed
above. Let $D$ denote the exterior covariant derivative of $\nabla$,
pulled back to $TM$. Since $\theta$ is the covariant differential
of the vector field $(p,v)\mapsto v$ along $\pi$, we have
$(D\theta)_i=\sum_j\Omega_{ij}v_j$. Also the exterior covariant
derivative of the curvature form $(\Omega_{ij})$ vanishes by
the second Bianchi identity.
Furthermore, $ds=\langle v,\theta\rangle$. At $(p,v)$ take $v=re_1$.
Then $ds=r\theta_1$, so $ds\wedge W_0=0$, and $(D\theta)_i=r\Omega_{i1}$.

Since the volume tensor is parallel and $(D\theta)_1=0$,
we may compute $dW_k$ by applying $D$ to each unpaired factor
$\theta_i$, $i\neq1$, in turn.
If $1$ is already paired with $j$, the terms cancel in pairs.
Indeed, interchanging $i$ and $j$ reverses the
sign of the permutation and leaves
$\Omega_{1j}\wedge\Omega_{i1}$ unchanged. Otherwise bring
$\theta_1$ and $\theta_i$ to the front, keeping the sign. Then
$
D(\theta_1\wedge\theta_i)=r\theta_1\wedge\Omega_{1i}
=ds\wedge\Omega_{1i}.
$
This gives each term of $ds\wedge W_{k+1}$ with $1$ paired
exactly once. All other terms contain $ds\wedge\theta_1=0$,
as claimed.
Now let the $W_k$ be any forms as in \eqref{eq:dW}.
If $f$ is smooth, then $f_k'=-f_{k-1}$ for $k\geq1$. So
\eqref{eq:dW} yields that
$$
d\Theta=\sum_{0\leq k\leq n/2}
\big(f_k'(s)\,ds\wedge W_k+f_k(s)\,ds\wedge W_{k+1}\big)=0.
$$
In general, $\Theta$ is the locally uniform limit
of the smooth closed $n$-forms obtained by replacing $f$ with the
functions $s\mapsto\int f(s+t)\phi(t)\,dt$, where $\phi\geq0$ is
smooth, has integral one, and is supported in $(0,\delta)$, as
$\delta\to0$.
The last identity in \eqref{eq:dW} gives
$W_k(0,W)=r^{2k}\,W_k(0,W)|_{(p,rv)}$. Letting $r\to0$ shows that
$W_k(0,W)=0$ for $k\geq1$. So only the term of $\Theta$ with
$k=0$ survives on vectors with vanishing horizontal components,
which yields that $\Theta(0,W)=f(s)\det W$. Thus the integral of
$\Theta$ over each fibre of $TM$ is one, by
\eqref{eq:normalization}.

By \eqref{eq:P}, $\Theta(I,H)=f(s)\detT(H)$, also when $f(s)=0$,
since then all $f_k(s)$ vanish. If $V$ is invertible, then
$(V,W)=(I,WV^{-1})\,V$ in block column notation. Thus
\eqref{eq:regular} follows by alternation.
Expanding in the vertical components gives a linear
combination of minors of $H$ with leading term $\det H$, obtained
by taking the vertical component in every column. The polynomial
is affine in rank-one directions. Indeed,
replacing $H$ by $H+t\,w\otimes w$ adds
$t\langle w,e_j\rangle(0,w)$ to the $j$-th column of $(I,H)$,
so all terms of degree at least two in $t$ vanish by alternation.

If $f(b)=0$, then
$f_k(s)\leq f(s)(b-s)^k/k!$ for $s\leq b$, by monotonicity.
So $f_k(s)/f(s)\to0$ for $k\geq1$ as $s$ approaches the first
zero of $f$ from below. Thus the coefficients of $\detT$ depend
continuously on $(p,v)$.
If $u$ is $\C^2$, then the tangent spaces of the graph of $\nabla u$
correspond to $(V,W)=(I,\nabla^2u)$, which yields the formula for
$(\nabla u)^*\Theta$.
\end{proof}

\subsection{Determinants}\label{sec:polynomials}
In $\R^n$ the ABP method compares the determinants of positive
semidefinite Hessians. To extend it, we need a set of symmetric
matrices on which $\detT$ is positive and at most equal to $\det$. Here we
show that the component of $\{\detT>0\}$ which contains all large
multiples of $I$ has these properties, provided that it consists
of positive definite matrices (Lemma~\ref{lem:ratio}). The
envelope in Section~\ref{sec:comparison} will be built from
functions whose Hessians lie in this set.

For $H$, $H'\in\Sym(n)$, we write
$H\geq H'$ or $H>H'$ when $H-H'$ is positive semidefinite or
positive definite respectively. Let $P$ be a polynomial on
$\Sym(n)$ with leading term $\det$, and
$\Ou(P)\subset\Sym(n)$ denote the connected component of $\{P>0\}$ which contains
$tI$ for all sufficiently large $t$.
For instance, $\Ou(\det)$ is the cone of positive definite matrices.
The quotient in the next lemma has a geometric interpretation.
For $H>0$, we may parametrize the graph of $H$ by its vertical
component. By \eqref{eq:regular},
$$
\Theta(H^{-1},I)=f(s)\frac{\detT(H)}{\det H}.
$$
Thus contracting the horizontal component by a factor $0<t\leq1$
amounts to replacing $H$ by $H/t$.

\begin{lemma}\label{lem:ratio}
Let $P$ be a polynomial on $\Sym(n)$ which is affine in
rank-one directions and has leading term $\det$.
Suppose that $\Ou(P)$ consists of positive definite
matrices. Then, for all
$H\in\Ou(P)$ and $H'\geq0$, $H+H'\in\Ou(P)$ and
$$
0<\frac{P(H)}{\det H}\leq\frac{P(H+H')}{\det(H+H')}\leq1.
$$
In particular,
\begin{equation}\label{eq:scale}
t^nP(H/t)\geq P(H)\qquad\text{for}\qquad0<t\leq1.
\end{equation}
\end{lemma}
\begin{proof}
Let $B\in\Sym(n)$ be a positive semidefinite matrix of rank one,
scaled so that $H-B$ is singular, i.e., the nonzero eigenvalue of
$H^{-1/2}BH^{-1/2}$ is one. Then $P(H-B)\leq0$. Otherwise $P$ would be
positive on the segment from $H$ to $H-B$, by affinity, and so
the singular matrix $H-B$ would lie in $\Ou(P)$. Thus, for $t\geq0$,
$$
P(H+tB)=(1+t)P(H)-tP(H-B)\geq(1+t)P(H),
$$
while $\det(H+tB)=(1+t)\det H$. So $H+tB\in\Ou(P)$ and
$P(H+tB)/\det(H+tB)\geq P(H)/\det H$. Since $H'$ is a sum of
positive semidefinite matrices of rank one, this yields the first
two inequalities. The last follows by adding $tI$ to $H+H'$
and letting $t\to\infty$. For $0<t\leq1$, taking $H'=(1/t-1)H$ yields
\eqref{eq:scale}.
\end{proof}

Until the end of Section~\ref{sec:comparison} we assume that
$\Ou(\detT)$ consists of positive definite
operators. Then we have the following characterization.

\begin{lemma}\label{lem:openclosed}
Let $H\in\Sym(n)$. Then $H\in\Ou(\detT)$ if and only if $H>0$ and
$t^n\detT(H/t)>0$ for $0<t\leq1$. In
particular, this condition is open in $(p,v,H)$.
\end{lemma}
\begin{proof}
If $H\in\Ou(\detT)$, then $H>0$ by assumption, and
$t^n\detT(H/t)>0$ by \eqref{eq:scale}.
For the converse, the ray $H/t$ lies in the required component
for small $t$, since the leading term is $\det$, and stays in
$\{\detT>0\}$ for $0<t\leq1$. So $H\in\Ou(\detT)$. At $t=0$ the
polynomial $t^n\detT(H/t)$ has value $\det H>0$, so openness
follows by compactness.
\end{proof}

\begin{note}
When $f$ is the Gaussian weight, $\Theta$ is
induced by the Gauss map of an isometric immersion of $M$ in
 $\R^{n+q}$. Let $NM$ be its normal bundle,
oriented compatibly with $TM$ and $\R^{n+q}$,
$g\colon TM\oplus NM\to\R^{n+q}$ be given by
$g(p,v,z)\coloneqq v+z$, and $\gamma$ be the standard Gaussian
volume form of $\R^{n+q}$. When $M=\R^n$, the composition of $g$ with
$p\mapsto(p,\nu(p))$ is the
Gauss map of $\Gamma$. Integrating $g^*\gamma$ over the fibres of
$NM$ yields $\Theta$, by \cite{lakos2010}*{Thm.~2}, where the
Gaussian is normalized as $e^{-|x|^2}$.
\end{note}

\section{Integration over Subgradient Graphs}\label{sec:subgradient}
In the ABP method one integrates over the graph of the gradient
of a convex function. The functions which we need, the indicator
function of $\Omega$ and the envelope below it, are not
differentiable. So we replace the graph of the gradient by the
subgradient graph, which contains all the subgradients at each
point. We show that this graph is an oriented
Lipschitz submanifold of the tangent bundle, describe its
tangent spaces, and parametrize it via the exponential map
(Section~\ref{sec:parametrization}). So we may
integrate forms over it.
Then we establish the two integrals which will be compared in
Section~\ref{sec:comparison}. The form $\Theta$ has integral one
over the subgradient graph of a convex function on a compact
convex set (Section~\ref{sec:mass}), while the integral of
$f(s)\,\theta_1\wedge\dots\wedge\theta_n$ over the subgradient
graph of the indicator function of $\Omega$ is
$\G(\Omega)/|\S^{n-1}|$ (Section~\ref{sec:curvature}).

\subsection{Regularity}\label{sec:parametrization}
We allow a function $u$ on an open set $U\subset M$ to take
the value $+\infty$. It is \emph{convex} if its composition
with every geodesic in $U$ is convex, and is \emph{locally convex}
if every point of $U$ has a neighborhood on which $u$ is convex.
Let $u$ be lower semicontinuous and locally convex on $U$.
Then $v\in T_pM$ is a \emph{subgradient} of $u$ at $p\in U$ if
$u(p)<\infty$ and the \emph{support inequality}
\begin{equation}\label{eq:support}
u(q)\geq u(p)+\langle v,\exp_p^{-1}(q)\rangle
\end{equation}
holds for all $q$ in a neighborhood of $p$.
The \emph{subgradient graph} of $u$ is the set
$$
\Sigma_u\coloneqq\big\{(p,v)\in TM\;\big|\;
\text{$v$ is a subgradient of $u$ at $p$}\big\}.
$$
If $u$ is $\C^1$, then $\Sigma_u$ is the
graph of $\nabla u$. For the theory of currents carried by subgradient
graphs in $\R^n$ see \cite{fu1989,tu-chen2018}.
A function $\phi$ \emph{touches $u$ from below} at $p$ if
$\phi(p)=u(p)$ and $\phi\leq u$ on a neighborhood of $p$.

\begin{lemma}\label{lem:parametrization}
Let $u$ be a lower semicontinuous locally convex function on an
open subset of $M$, which is finite somewhere. Then
$\Sigma_u$ is a Lipschitz submanifold of $TM$ of dimension $n$. At
almost every point $(p,v)$ of $\Sigma_u$, its tangent space is
spanned by the columns of $(A,I-A)$,
where $A\in\Sym(n)$ and $0\leq A\leq I$. For $H>0$ with $(I+H)^{-1}>A$,
there is a smooth function touching $u$
from below at $p$ with gradient $v$
and Hessian $H$.
\end{lemma}
\begin{proof}
Fix $(p_0,v_0)\in\Sigma_u$. Take normal coordinates $x$ centered
at $p_0$ and represent vectors by the coordinates of their dual
covectors. Set $\widetilde u(x)\coloneqq u(x)+|x|^2/2$ on a small
closed ball about $p_0$ on which $u$ is convex, and extend it
by $+\infty$ outside.
For $0<\delta<1$ and $\xi$ near $v_0$, the function
$|x|^2/2-\langle\xi,x\rangle$ has Riemannian Hessian at least
$(1-\delta)I$ on the ball if it is sufficiently small, since
its Hessian at $p_0$ is $I$. Thus
$\widetilde u(x)-\langle\xi,x\rangle$ is strongly convex along
geodesics and has a unique minimizer $x_\xi$.
For $\xi$, $\eta$ near $v_0$, applying strong convexity at
$x_\xi$ and $x_\eta$ and adding gives
$$
(1-\delta)\dist(x_\xi,x_\eta)^2
\leq\langle\xi-\eta,x_\xi-x_\eta\rangle.
$$
Since $|x_\xi-x_\eta|\leq\dist(x_\xi,x_\eta)$ by convexity of
the distance between radial geodesics, $\xi\mapsto x_\xi$ is
$1/(1-\delta)$-Lipschitz. The Fenchel conjugate $w$ of
$\widetilde u$ has $Dw(\xi)=x_\xi$, cf.~\cite{moreau1965}.
Now $x_{v_0}=0$ by the support inequality, so $x_\xi$ is interior
for $\xi$ near $v_0$. By directional derivatives along geodesics,
$x=x_\xi$ if and only if $(x,\xi-x)\in\Sigma_u$ there. Thus
$$
\xi\longmapsto\big(Dw(\xi),\xi-Dw(\xi)\big),
\qquad\qquad (x,v)\longmapsto x+v
$$
give mutually inverse Lipschitz maps near $(p_0,v_0)$. This is
Minty's parametrization \cite{minty1962,alberti-ambrosio1999}.
So $\Sigma_u$ is a Lipschitz submanifold of dimension $n$.
At almost every $(p,v)$ the parametrization is differentiable.
This remains so when the normal coordinates are centered at $p$,
since the two parametrizations differ by a bi-Lipschitz map which
is smooth in the old one.

In these coordinates $p=0$, $\xi=v$, and $A\coloneqq D^2w(v)$
is symmetric and nonnegative. Since the Christoffel symbols
vanish at $p$, the derivative of the parametrization has components
$(A,I-A)$. Shrinking the ball does not change $w$ near $v$,
since $Dw(v)=0$ and $Dw$ is continuous. Thus the Lipschitz
bound above gives $A\leq I$ upon letting $\delta\to0$.

Finally, if $(I+H)^{-1}>A$, the quadratic polynomial with the
same value and gradient as $w$ at $v$ and Hessian $(I+H)^{-1}$
lies above $w$ near $v$. Its conjugate thus lies below
$\widetilde u$ near $0$, since the maximizer for the quadratic
is $v+(I+H)x$. Subtracting $|x|^2/2$ shows that
$u(p)+\langle v,x\rangle+\langle Hx,x\rangle/2$ touches $u$ from
below.
\end{proof}

By Lemma~\ref{lem:parametrization}, $\Sigma_u$ has a tangent space
at almost every point $(p,v)$, and the map
$T_{(p,v)}\Sigma_u\to T_pM$, which sends a tangent vector to the sum
of its horizontal and vertical components, is an isomorphism. We
orient $\Sigma_u$ so that this map preserves orientation. Then the
basis given by the lemma is oriented, and when $u$ is $\C^2$,
$\pi\colon\Sigma_u\to M$ preserves orientation.

We also need subgradient graphs of functions which are not convex,
such as the obstacles in Section~\ref{sec:comparison}. Let $u$ be
a lower semicontinuous function on a nonempty compact set
$C\subset M$, finite somewhere, extended by $+\infty$ outside $C$.
Its \emph{subgradient graph} $\Sigma_u$ consists of all
$(p,v)\in TM$ with $u(p)<\infty$ such that \eqref{eq:support}
holds for all $q\in C$.
When $C$ and $u$ are convex, this agrees with the local
definition for the extension, by convexity along geodesics.
For $u=0$ on a convex set
$C$, we obtain the zero section over $C$ and the cone of outward
normals of $C$. Let $E\colon TM\to M$ be given by
$E(p,v)\coloneqq\exp_p(v)$. The next lemma shows that,
when $C$ and $u$ are convex, $E^{-1}$ parametrizes $\Sigma_u$ by
$M$, which we will use to compute integrals over $\Sigma_u$.

\begin{lemma}\label{lem:exp}
Let $u$ be a lower semicontinuous function on a nonempty compact
set $C\subset M$, which is finite somewhere. Then $E$ is injective
on $\Sigma_u$, $\rho\coloneqq\pi\circ E^{-1}$ is $1$-Lipschitz, $dE$
preserves orientation, and
$\theta_1\wedge\dots\wedge\theta_n\geq0$ on $\Sigma_u$. If $C$ and
$u$ are convex, then $E(\Sigma_u)=M$, and $\rho(z)$ minimizes
$u+\dist(\cdot,z)^2/2$ on $C$.
\end{lemma}
\begin{proof}
For $(p,v),(q,w)\in\Sigma_u$, adding the two support inequalities
gives $\langle v,\exp_p^{-1}(q)\rangle+
\langle w,\exp_q^{-1}(p)\rangle\leq0$. Thus, by the first
variation formula and convexity of the distance between geodesics,
$
\dist(\exp_p(tv),\exp_q(tw))\geq\dist(p,q),
$
$
t\geq0.
$
Hence $E$ is injective on $\Sigma_u$, and $\rho$ is $1$-Lipschitz.
So $E^{-1}(z)=(\rho(z),\exp_{\rho(z)}^{-1}(z))$ is locally Lipschitz.
Thus $\Sigma_u$ is countably $n$-rectifiable, and is closed by
lower semicontinuity. Also $u(p)$ is continuous on $\Sigma_u$,
since the two support inequalities give
$|u(p)-u(q)|\leq\max\{|v|,|w|\}\dist(p,q)$.

At almost every $(p,v)\in\Sigma_u$, let $(X,Y)$ be the components
of a tangent vector. Passing to the limit along secants in the
distance inequality gives $|J(t)|\geq|X|$ for the Jacobi field
along $t\mapsto\exp_p(tv)$ with initial data $X,Y$. Hence
$2\langle X,Y\rangle=(|J|^2)'(0)\geq0$. Thus $(X,Y)\mapsto sX+Y$
is an isomorphism for $s>0$. We orient $\Sigma_u$ by $s=1$ as
above. Letting $s\to0$ gives $\theta_1\wedge\dots\wedge\theta_n\geq0$
on $\Sigma_u$. Also $dE$ preserves orientation, since it sends
$(X,Y)$ to $J(1)$, and deforming $v$ to $0$ with fixed initial
data deforms this map to $X+Y$ through isomorphisms by convexity
of $|J|^2$.

If $C$ and $u$ are convex, $E$ maps $\Sigma_u$ onto $M$. Indeed,
$\rho(z)$ is the unique minimum point of $u+\dist(\cdot,z)^2/2$
on $C$, since nonnegativity of its directional derivatives at
$p$ along geodesics in $C$ is equivalent to
$(p,\exp_p^{-1}(z))\in\Sigma_u$, cf.~\cite{mayer1998,bacak2014}.
\end{proof}

\subsection{Mass}\label{sec:mass}
Here we show that $\Theta$ has total mass one on the subgradient
graph of a convex function. First we need a continuity property:
integrals of forms over subgradient graphs converge when the
functions do, in particular for increasing limits of convex
functions. This is a version of Attouch's theorem on convergence of
subgradients \cite{rockafellar-wets1998}*{Thm.~12.35}.

\begin{lemma}\label{lem:continuity}
Let $u_j$ and $u$ be lower semicontinuous convex functions on
a compact convex set $C$, each finite somewhere.
Suppose $u_j\to u$ pointwise and
$\liminf_j u_j(x_j)\geq u(x)$ whenever $x_j\to x$ in $C$.
Then for every continuous
compactly supported $n$-form $\Psi$ on $TM$,
$
\lim_{j\to\infty}\int_{\Sigma_{u_j}}\Psi=\int_{\Sigma_u}\Psi.
$
\end{lemma}
\begin{proof}
For each $z\in M$ the minimizing points $\rho_j(z)$ of
Lemma~\ref{lem:exp} converge to
$\rho(z)$. Indeed, comparing the minima with the values at $\rho(z)$
and using the lower limit inequality shows that every limit
point minimizes $u+\dist(\cdot,z)^2/2$ on $C$. Since the maps
$\rho_j$ are $1$-Lipschitz, the convergence is locally uniform.
Thus the parametrizations
$$
z\longmapsto\big(\rho_j(z),\exp_{\rho_j(z)}^{-1}(z)\big)
$$
converge locally uniformly to the corresponding parametrization
of $\Sigma_u$, with uniformly bounded Lipschitz constants on
compact sets. The pullbacks are supported in the fixed compact
set $E(\operatorname{supp}\Psi)$.
For smooth $\Psi$, let $q_t(z)$ run along the geodesic from
$\rho_j(z)$ to $\rho(z)$, $0\leq t\leq1$. The homotopy
$$
(z,t)\longmapsto\big(q_t(z),\exp_{q_t(z)}^{-1}(z)\big)
$$
projects under $E$ to $z$, so its pullback of $\Psi$ vanishes
outside the same compact set in $z$. By Stokes' theorem the difference of the two
integrals is the integral of $d\Psi$ over the homotopy, which
tends to zero since the derivative in the homotopy parameter
tends uniformly to zero and all other derivatives are uniformly
bounded. Uniform approximation with support in a fixed compact
set gives the result for continuous forms.
\end{proof}

If $u_j\uparrow u$, the lower limit inequality is automatic,
since $\liminf_j u_j(x_j)\geq u_k(x)$ for each $k$.
Also, if finite locally convex functions $u_j$ converge locally
uniformly to $u$ on an open set $U$, the same conclusion holds
for continuous forms on $TU$ whose support projects into a
compact subset of $U$. Indeed, localize to the interiors of small
closed balls and use the local uniform bound on subgradients,
which follows by taking difference quotients along geodesics.
In particular, nonnegativity of a continuous $n$-form $\Psi$
on the graphs passes to the limit. Indeed, apply
Lemma~\ref{lem:continuity} to $\chi\Psi$ for all nonnegative
continuous functions $\chi$ of compact support.

The following proposition generalizes the fact that $\Theta$ has
integral
one on each fibre of $TM$. We write $|\Theta|$ on $\Sigma_u$ for
the absolute value of the restriction of $\Theta$ to its tangent
spaces, i.e., the total variation of the induced measure.

\begin{proposition}\label{lem:mass}
Let $C\subset M$ be a compact convex set, and $u$ be a lower
semicontinuous convex function on $C$, finite somewhere. Then
$$
\int_{\Sigma_u}\Theta=1.
$$
Furthermore, for every compact set $X\subset M$, the integral of
$|\Theta|$ over the part of $\Sigma_u$ where $|v|\geq r$ tends to
zero as $r\to\infty$, uniformly for all such $u$ with $C\subset X$.
The same holds for $f(s)\,\theta_1\wedge\dots\wedge\theta_n$
in place of $\Theta$.
\end{proposition}
\begin{proof}
First suppose that $f$ has compact support. Fix $o\in C$, and
let $q_t(z)$ run along the geodesic from $\rho(z)$ to $o$,
$0\leq t\leq1$. Then
$(z,t)\mapsto\big(q_t(z),\exp_{q_t(z)}^{-1}(z)\big)$ is a homotopy from the
parametrization $E^{-1}$ of $\Sigma_u$ to the parametrization
$\exp_o^{-1}$ of the fibre $T_oM$. Its pullback of $\Theta$ vanishes for $z$
outside a fixed compact set, since $q_t(z)\in C$. Thus the
integrals agree by Stokes' theorem, using the smooth closed
approximations in Proposition~\ref{prop:thom}, which have the same
support bound in the fibres.

For a general weight, let $\lambda$ be the measure on $[0,\infty)$
with $\lambda([r,\infty))=f(r^2/2)$. By Fubini's theorem,
$$
f_k(s)=\int_{\sqrt{2s}}^\infty\frac{(r^2/2-s)^k}{k!}\,d\lambda(r),
\qquad
\int_0^\infty r^n\,d\lambda(r)=\frac{n}{|\S^{n-1}|}.
$$
For $r\geq1$, parametrize $\Sigma_u$ by applying the construction
of $E^{-1}$ to $u/r$ and multiplying the fibre coordinate by $r$.
Over $|v|\leq r$ the parameter $z$ lies within distance one of $X$.
Since the minimizing point for $u/r$ is $1$-Lipschitz in $z$, the
parametrization of $\Sigma_{u/r}$ is uniformly Lipschitz on this set, by smoothness of
$(p,z)\mapsto\exp_p^{-1}(z)$. Thus $\delta_r^*W_k=r^{n-2k}W_k$
yields
$$
\int_{\Sigma_u\cap\{|v|\leq r\}}|W_k|\leq cr^{n-2k}.
$$
Here $c$ depends only on $X$ and the forms $W_k$.
In the formula for $f_k$, the integrand is at most $r^{2k}$.
So Fubini's theorem bounds the integral of $|\Theta|$ over
$|v|\geq R\geq1$ by $c\int_R^\infty r^n\,d\lambda(r)$, proving the
second claim. Applying the same estimate to
$\theta_1\wedge\dots\wedge\theta_n$, which scales by $r^n$, gives
the last claim. The same bound applies to the integral over all of
$\Sigma_u$ of the absolute error made by truncating $\lambda$ at $R$.
The truncated weight $(f-f(R^2/2))_+$ has compact support and its
normalizing factor tends to one. This proves the first claim.
\end{proof}

\subsection{Curvature}\label{sec:curvature}
Here we compute the integral of
$f(s)\,\theta_1\wedge\dots\wedge\theta_n$ over the subgradient
graph of the indicator function of a convex set. Let $\Omega\subset M$ be a nonempty
compact convex set, which may have no interior points, and
$\Sigma_\Omega$ be the subgradient graph of its indicator function, i.e., the function $0$ on $\Omega$.
For a set or point $X$ of $M$, let
$$
d_X(p)\coloneqq\inf_{x\in X}\dist(p,x)
$$
be the distance of $p\in M$ from $X$, where $\dist$ denotes
the Riemannian distance in $M$.
For $t>0$, the set $\Omega_t\coloneqq\{d_\Omega\leq t\}$ is bounded by a $\C^{1,1}$
convex hypersurface $\Gamma_t$ \cite{ghomi-spruck2022-isoperimetric}*{Lems.~2.6, 3.1}. Set
$$
\G(\Omega)\coloneqq\lim_{t\to0}\G(\Gamma_t).
$$
This limit exists by the following proposition.
When $\Omega$ has interior points, and so is bounded by a convex
hypersurface $\Gamma$, $\G(\Omega)=\G(\Gamma)$.

\begin{proposition}\label{lem:distance}
For every continuous function $\chi$ on $[0,\infty)$ with compact support,
$$
\int_{\Sigma_\Omega}\chi(|v|)\,\theta_1\wedge\dots\wedge\theta_n
=\G(\Omega)\int_0^\infty\chi(r)\,r^{n-1}\,dr.
$$
In particular,
$$
\int_{\Sigma_\Omega}f(s)\,\theta_1\wedge\dots\wedge\theta_n
=\frac{\G(\Omega)}{|\S^{n-1}|}.
$$
Furthermore, if $\G(\Omega)>0$, then the support of the measure
$f(s)\,\theta_1\wedge\dots\wedge\theta_n$ on $\Sigma_\Omega$ contains $(p,0)$
for some $p\in\Omega$.
\end{proposition}
\begin{proof}
First suppose that $\Omega$ is bounded by a $\C^{1,1}$ hypersurface $\Gamma$. The
tangent vectors of the zero section over the interior of
$\Omega$ have vanishing vertical components, and the zero section
over $\Gamma$ has measure zero. The rest of $\Sigma_\Omega$ is parametrized by
$$
(r,p)\longmapsto\big(p,r\nu(p)\big),\qquad r>0,\; p\in\Gamma,
$$
which is locally bi-Lipschitz. The vertical components of its derivative are
$\nu$ and $r\nabla\nu=rS$. So $\theta_1\wedge\dots\wedge\theta_n$ pulls back to
$r^{n-1}GK\,dr\wedge\dvol_\Gamma$, up to a sign, which is positive by
Lemma~\ref{lem:exp}, since $GK\geq0$. This yields the first formula, by Fubini's
theorem.

In general, the indicator functions of $\Omega_t$ increase to that of $\Omega$
as $t\to0$. So, by Lemma~\ref{lem:continuity}, the integrals over
$\Sigma_{\Omega_t}$ converge to that over $\Sigma_\Omega$. Taking $\chi\geq0$ with
$\chi\not\equiv0$ shows that $\G(\Gamma_t)$ converges, and the first formula
follows. Approximating $r\mapsto f(r^2/2)$ by an increasing sequence of functions
$\chi$ yields the second formula, by \eqref{eq:normalization}, since
$\theta_1\wedge\dots\wedge\theta_n\geq0$ on $\Sigma_\Omega$.
If $\G(\Omega)>0$, then the part of $\Sigma_\Omega$ where $|v|<\delta$ has
positive measure for every $\delta>0$, since $f(0)>0$. So the last claim follows
by compactness of $\Omega$.
\end{proof}

\section{The ABP Method in Cartan--Hadamard Manifolds}\label{sec:comparison}

Here we reduce the total curvature inequality \eqref{eq:tcc} to three
conditions on the Thom forms $\Theta$  (Theorem~\ref{thm:reduction}).  We also study the case of equality.

\subsection{Overview}\label{sec:abp}
The argument extends the ABP method
\cite{gilbarg-trudinger2001}*{Sec.~9.1}. That
method concerns a $\C^2$ function $u$ on a bounded domain
$D\subset\R^n$ with $u\geq0$ on $\partial D$ and
$m\coloneqq-\min u>0$. It bounds the volume of the ball $B$ of
radius $m/\operatorname{diam}D$, centered at the origin, by the
integral of $\det\nabla^2u$ over part of $D$. This yields
the ABP maximum principle. To this
end, $u$ is replaced by its convex envelope $\ol u$, the largest
convex function below $u$, and three facts are combined. First, the
image of $\nabla\ol u$ contains $B$, by Alexandrov's comparison
lemma \cite{gutierrez2001}*{Lem.~1.4.1}. Second, the measure of this
image is the integral of $\det\nabla^2\ol u$ over the contact set
$\{\ol u=u\}$, since elsewhere $\ol u$ is affine along segments.
Third, $\nabla^2\ol u\leq\nabla^2u$ almost everywhere on the contact set.

Here $u$ is the indicator function of $\Omega$, the graphs of
gradients are replaced by subgradient graphs, and the role of $\det$ is
played by $\detT$. In $\R^n$, the envelope is built from smooth functions
whose Hessians lie in the closure of $\Ou(\det)$. Accordingly, we build
$\ol u$ from smooth functions $\phi$ whose Hessians lie in
$\Ou(\detT)$
at each point $(p,\nabla\phi(p))$, where $0<\detT\leq\det$
by Lemma~\ref{lem:ratio}.

The argument again rests on three facts. First, $\Theta$ has
integral one over the subgradient graph of $\ol u$
(Proposition~\ref{lem:mass}). Second, $\Theta$ is nonpositive on the part of this graph which lies off the contact set. This
holds when the contraction inequality \eqref{eq:contraction} is satisfied
(Lemma~\ref{lem:support}), because there the functions $\phi$ do not
touch $\ol u$ from below, since otherwise we could raise it locally.
Third, the same inequality yields that
$\Theta\leq f(s)\,\theta_1\wedge\dots\wedge\theta_n$ on this graph. The
part over the contact set lies in the subgradient graph of $u$, over
which the integral of the latter form is $\G(\Gamma)/|\S^{n-1}|$
(Proposition~\ref{lem:distance}).

\subsection{\texorpdfstring{$\Theta$}{Theta}-convexity}\label{sec:contact}
We call a smooth function $u$ on an open subset of $M$
\emph{$\Theta$-convex} if
$\nabla^2u(p)\in\Ou(\detT)$ at $(p,\nabla u(p))$ for each $p$.
Such a function is locally convex by our assumption on $\Ou(\detT)$.
These functions are strictly subharmonic, in the sense of Harvey and
Lawson \cite{harvey-lawson2011}, for the set of $2$-jets whose gradient $v$
and Hessian $H$ at $p$ satisfy $H\in\ol{\Ou(\detT)}$ at $(p,v)$.
For a $\Theta$-convex function $u$, set $v\coloneqq\nabla u(p)$
and $H\coloneqq\nabla^2u(p)$. For $0<t\leq1$,
$$
\Theta(tI,H)=f(s)t^n\detT(H/t)\geq f(s)\detT(H)=\Theta(I,H),
$$
by \eqref{eq:regular} and \eqref{eq:scale}. At $t=0$ we obtain
$f(s)\det H$, by Proposition~\ref{prop:thom}. Thus contracting the horizontal
components can only increase the value of $\Theta$. This comparison
makes sense even where the projection of $\Sigma_u$ into $M$ is singular,
where $\Sigma_u$ may carry mass which the Hessian of $u$ does not
detect.

Accordingly we consider the condition that at almost every point
of $\Sigma_u$, for an oriented basis of the tangent space with
horizontal and vertical components $V$, $W$,
\begin{equation}\label{eq:contraction}
\Theta(tV,W)\geq\Theta(V,W)\qquad\text{for}\qquad0\leq t\leq1.
\end{equation}
A change of the oriented basis multiplies both sides of
this inequality by the same positive factor. So it suffices to
check \eqref{eq:contraction} for some oriented basis at each point.
For $t=0$, \eqref{eq:contraction} and Proposition~\ref{prop:thom}
yield that $\Theta\leq f(s)\,\theta_1\wedge\dots\wedge\theta_n$
on $\Sigma_u$.

Let $u$ be the maximum of finitely many smooth $\Theta$-convex
functions. Then it suffices to check \eqref{eq:contraction} where $V$ is
singular. Indeed, $V$ is singular at almost every point of $\Sigma_u$ which lies
over the set where $u$ is not differentiable, by the area formula, since this
set has measure zero. All other points of $\Sigma_u$ lie in the gradient graph
of one of the given functions, whose tangent space agrees with that of
$\Sigma_u$ almost everywhere, by the density theorem.
The following observation explains why we contract through all
$t\in[0,1]$.

\begin{lemma}\label{lem:support}
Let $u$ be a lower semicontinuous locally convex function on
an open subset of $M$ such
that \eqref{eq:contraction} holds at almost every point of
$\Sigma_u$. Then for almost every point $(p,v)$ of $\Sigma_u$ where
$\Theta(V,W)>0$, there exists a $\Theta$-convex function on a
neighborhood of $p$ which touches $u$ from below at $p$, and whose
gradient at $p$ is $v$.
\end{lemma}
\begin{proof}
Let $V\coloneqq A$, $W\coloneqq I-A$, with $A$ as in
Lemma~\ref{lem:parametrization}. By
\eqref{eq:contraction}, $\Theta(tV,W)\geq\Theta(V,W)>0$ for
$0\leq t\leq1$. In particular $\Theta(0,W)>0$. So $W$ is invertible
by Proposition~\ref{prop:thom}, i.e., $A<I$. For small
$\epsilon>0$ set $H\coloneqq(A+\epsilon I)^{-1}-I>0$. By
compactness, for all $0<t\leq1$,
$$
0<\Theta\big(t(A+\epsilon I),I-A-\epsilon I\big)
=f(s)t^n\det(A+\epsilon I)\,\detT(H/t).
$$
Thus $H\in\Ou(\detT)$ by Lemma~\ref{lem:openclosed}.
Since $(I+H)^{-1}>A$, Lemma~\ref{lem:parametrization} gives
a smooth function touching $u$ from below at $p$, with gradient
$v$ and Hessian $H$ there.
By Lemma~\ref{lem:openclosed}, it is $\Theta$-convex
near $p$.
\end{proof}

\subsection{The \texorpdfstring{$\Theta$}{Theta}-convex envelope}\label{sec:envelope}
Let $h$ be a bounded lower semicontinuous function on a nonempty
compact set $D\subseteq\ol B_R(o)\subset M$.
Let $\F$ consist of the continuous functions $w$ on $\ol B_R(o)$
with $w\leq h$ on $D$ which near each interior point are maxima
of finitely many smooth $\Theta$-convex functions.
We call their supremum $\ol u$ the \emph{$\Theta$-convex envelope}
of $h$. We impose no boundary values on $w$ and allow
$\ol u$ to take the value $+\infty$.

\begin{lemma}\label{lem:envelope}
If $\F$ is nonempty, then $\ol u$ is a lower semicontinuous convex
function and $w_j\uparrow\ol u$ for some $w_j\in\F$. No $\Theta$-convex function touches $\ol u$ from below in $B_R(o)$
outside the contact set $\{p\in D\mid\ol u(p)=h(p)\}$.
\end{lemma}
\begin{proof}
Each $w\in\F$ is convex. The open sets $\{(p,t)\mid t<w(p)\}$,
$w\in\F$, cover $\{(p,t)\mid t<\ol u(p)\}$. Take a countable
subcover and form successive finite maxima of the corresponding
functions. This gives the desired sequence, since $\F$ is closed
under maxima.
Suppose a $\Theta$-convex function $\phi$ touches
$\ol u$ from below at $p$ off the contact set. By
Lemma~\ref{lem:openclosed},
$\psi\coloneqq\phi-\epsilon d_p^2$, where $d_p$ is the
distance from $p$, is $\Theta$-convex
on a small closed ball $Y\subset B_R(o)$ about $p$ for small
$\epsilon>0$. We may take $Y$ so small that $\psi<h$ on
$Y\cap D$, by lower semicontinuity of $h$. Also $\psi<\ol u$
on $\partial Y$, so $\psi<w_j$ there for some $j$ by compactness.
Both inequalities persist after adding a small positive constant
to $\psi$. Replacing $w_j$ by $\max\{w_j,\psi\}$ on $Y$ now
contradicts the definition of $\ol u$ at $p$.
\end{proof}

\subsection{The reduction}
We can now state the criterion for \eqref{eq:tcc}. Its last
condition will ensure that $\Theta\leq0$ off the contact set, which is the analogue of the fact that the convex envelope of
a continuous function in $\R^n$ has no Monge--Amp\`ere mass off
its contact set.

\begin{theorem}\label{thm:reduction}
Suppose that there exists a Thom form $\Theta$ on $TM$, given by
\eqref{eq:Theta} for some weight $f$ and forms $W_k$ as in
\eqref{eq:dW}, such that
\begin{enumerate}
\item[(i)] $\Ou(\detT)$ consists of positive definite operators at
every point of $TM$,
\item[(ii)] sufficiently large multiples of the squared distance
function from each point of $M$ are $\Theta$-convex on bounded
open sets,
\item[(iii)] the contraction inequality \eqref{eq:contraction} holds at
almost every point of the subgradient graph of the maximum of any finite
collection of smooth $\Theta$-convex functions on an open set.
\end{enumerate}
Then for every bounded lower semicontinuous function $h$ on a
nonempty compact set $D$ in a ball $B_R(o)\subset M$, extended by
$+\infty$ off $D$,
\begin{equation}\label{eq:budget}
1\leq\int_C f(s)\,\theta_1\wedge\dots\wedge\theta_n
\leq\int_{\Sigma_h}f(s)\,\theta_1\wedge\dots\wedge\theta_n,
\end{equation}
where $C$ is the part of $\Sigma_{\ol u}$ over the contact set of
the $\Theta$-convex envelope $\ol u$ of $h$. In particular,
$\G(\Omega)\geq|\S^{n-1}|$ for every nonempty
compact convex set $\Omega\subset M$.
\end{theorem}
\begin{proof}
Choose $r<R$ with $D\subset B_r(o)$. By (ii),
$\min h+\lambda(d_o^2-r^2)\in\F$ for all sufficiently large
$\lambda$. Thus $\ol u$ is finite on $D$ and infinite outside
$\ol B_r(o)$. In particular, $\Sigma_{\ol u}$ lies over $B_R(o)$.
By Lemma~\ref{lem:envelope}, there are $w_j\in\F$ with $w_j\uparrow\ol u$.
By (iii), \eqref{eq:contraction} holds almost everywhere on $\Sigma_{w_j}$ over
$B_R(o)$. So it holds almost everywhere on $\Sigma_{\ol u}$. Indeed, apply
Lemma~\ref{lem:continuity} to the forms
$(V,W)\mapsto\Theta(tV,W)-\Theta(V,W)$, first for rational $t$, and then use
continuity in $t$.

Now, by Lemma~\ref{lem:support}, at almost every point of $\Sigma_{\ol u}$ where
$\Theta>0$, a $\Theta$-convex function touches $\ol u$ from below. By
Lemma~\ref{lem:envelope}, this does not happen off the contact set. So
$\Theta\leq0$ almost everywhere on $\Sigma_{\ol u}\setminus C$. Furthermore,
$\Theta\leq f(s)\,\theta_1\wedge\dots\wedge\theta_n$ on $\Sigma_{\ol u}$ by
\eqref{eq:contraction} with $t=0$. Hence, by Proposition~\ref{lem:mass},
$$
1=\int_{\Sigma_{\ol u}}\Theta\leq\int_C\Theta
\leq\int_C f(s)\,\theta_1\wedge\dots\wedge\theta_n.
$$
Since $\ol u\leq h$ on $D$ with equality on the contact set,
$C\subset\Sigma_h$. By the density theorem the two
graphs have the same tangent space almost everywhere on $C$,
with the same orientation by Section~\ref{sec:parametrization}.
This yields \eqref{eq:budget}, since
$\theta_1\wedge\dots\wedge\theta_n\geq0$ on $\Sigma_h$ by
Lemma~\ref{lem:exp}.
Taking $h=0$ on $\Omega$ gives
$1\leq\G(\Omega)/|\S^{n-1}|$ by Proposition~\ref{lem:distance}.
\end{proof}

\subsection{The case of equality}\label{sec:equality}
When $\G(\Omega)=|\S^{n-1}|$, we show that $\ol u=0$
on $\Omega$. Then the Hessians of the functions which
approximate $\ol u$ from below show that $\detT(tI)=t^n$ at $(p,0)$ for every
interior point $p$ of $\Omega$, which forces $K$ to vanish
(Lemma~\ref{lem:body}). First we show that the
part of $\Sigma_{\ol u}$ over the contact set contains the support of the measure
$f(s)\,\theta_1\wedge\dots\wedge\theta_n$ on $\Sigma_\Omega$.

\begin{lemma}\label{lem:equality}
Suppose that the hypotheses of Theorem~\ref{thm:reduction} hold
and $\G(\Omega)=|\S^{n-1}|$. Let $\ol u$ be the
$\Theta$-convex envelope of the function $0$ on $\Omega$, and $C$ be the
part of $\Sigma_{\ol u}$ over the contact set. Then $C$
contains the support
of the measure $f(s)\,\theta_1\wedge\dots\wedge\theta_n$
on $\Sigma_\Omega$. Furthermore, $\ol u\geq0$ on $M$ and
$\ol u=0$ on $\Omega$.
\end{lemma}
\begin{proof}
By Proposition~\ref{lem:distance}, the last integral in
\eqref{eq:budget} equals $\G(\Omega)/|\S^{n-1}|=1$.
Thus $\Sigma_\Omega\setminus C$ has measure zero. Furthermore,
$C$ is closed, since $\Omega$ is closed and $\ol u(p)$ is
continuous on $\Sigma_{\ol u}$. So $C$ contains the support. By Proposition~\ref{lem:distance},
the support contains some $(p,0)$, since $\G(\Omega)>0$. Hence $\ol u\geq\ol u(p)=0$ everywhere,
while $\ol u\leq0$ on $\Omega$.
\end{proof}

Now we consider the case where $\Omega$ has interior points.

\begin{lemma}\label{lem:body}
Suppose that the hypotheses of
Theorem~\ref{thm:reduction} hold with $W_k$ given by
\eqref{eq:W}, and $\G(\Omega)=|\S^{n-1}|$.
Then $K\equiv0$ on the interior of $\Omega$.
\end{lemma}
\begin{proof}
By Lemmas~\ref{lem:equality} and~\ref{lem:envelope}, we can
choose $w_j\in\F$ increasing to zero on $\Omega$. Let $p$ be an interior point of $\Omega$, and
$\epsilon>0$. Then the maxima of $w_j-\epsilon d_p^2$ on a small closed ball
about $p$ occur at points $p_j$ which converge to $p$. One of the smooth
$\Theta$-convex functions whose maximum is $w_j$ near $p_j$ has the
same value as $w_j$ at $p_j$. So its gradient at $p_j$ is
$\epsilon\nabla d_p^2$, and its Hessian is at most $\epsilon\nabla^2d_p^2$. Hence
$\epsilon\nabla^2d_p^2\in\Ou(\detT)$ at $(p_j,\epsilon\nabla d_p^2(p_j))$, by
Lemma~\ref{lem:ratio}. By the same lemma,
$0<\detT(\epsilon\nabla^2d_p^2)\leq\det(\epsilon\nabla^2d_p^2)$ there. Letting
$j\to\infty$, and setting $t\coloneqq2\epsilon$, we obtain
$$
0\leq\detT(tI)\leq t^n\qquad\text{at $(p,0)$, for all $t>0$.}
$$
Thus $\detT(tI)$, which is a monic polynomial of degree $n$ in $t$, vanishes to
order $n$ at $t=0$, and so is equal to $t^n$. On the other hand, by
\eqref{eq:Theta}, its coefficient of $t^{n-2}$ is
$$
\frac{f_1(0)}{f(0)}\sum_{i<j}K(e_i,e_j)
$$
for any orthonormal basis $e_i$ of $T_pM$. Hence $K=0$ at $p$, since $K\leq0$ and
$f_1(0)>0$.
\end{proof}

Conversely, if $K\equiv0$ on $\Omega$, then
$\G(\Gamma)=|\S^{n-1}|$, since $\Omega$ is then isometric to a
convex body in $\R^n$.

\section{Dimension Four}\label{sec:four}

Here we prove case (i) of Theorem~\ref{thm:main} by verifying the
conditions of Theorem~\ref{thm:reduction} for suitable weights:

\begin{proposition}\label{prop:four}
Let $n=4$, and $\Theta$ be given by \eqref{eq:Theta} with
$f(s)\coloneqq c\,(1-2s/a^2)_+^\gamma$, where $a>0$,
$0<\gamma\leq1/2$, and $c$ is determined by
\eqref{eq:normalization}. Then $\Theta$ satisfies conditions
\textup{(i)}--\textup{(iii)} of Theorem~\ref{thm:reduction}.
\end{proposition}

The case of equality then follows from Lemma~\ref{lem:body}.
The proof of the above proposition is organized as follows.
In dimension four,
$
\Theta=f(s)W_0+f_1(s)W_1+f_2(s)W_2,
$
 where
$W_0=\theta_1\wedge\dots\wedge\theta_4$ involves no curvature.
We show that the other two terms are given by the trace and the
Pfaffian of $\Rm$, and that condition (i) holds precisely
when the Pfaffian term is dominated by the square of the trace
term (Section~\ref{sec:positivity}). So we bound the Pfaffian of a
curvature operator with nonpositive sectional curvatures by the
square of its trace (Section~\ref{sec:curvop}). Then we
verify the other two conditions (Section~\ref{sec:prooffour}).

The above bound requires that $ff_2\leq(3/5)f_1^2$. Since
$f_2'=-f_1$ and $f_2''=f$, this means that $f_2^{2/5}$ is concave where it is
positive. So $f_2$, which is nonincreasing, must have compact support, which rules out the Gaussian
weight. For the above weights, $f_2^{2/5}$ is a constant multiple of
$(1-2s/a^2)_+^{2(\gamma+2)/5}$, which is concave where it is positive if and only if
$\gamma\leq1/2$, and is affine there when $\gamma=1/2$.

\subsection{Positivity}\label{sec:positivity}
First we compute $\detT$ in dimension four.
For $H>0$, let $\Rm_H$ be the bilinear form on $\Lambda^2T_pM$
given by
$$
\Rm_H(x\wedge y,z\wedge w)\coloneqq
\Rm_p\big(H^{-1/2}x\wedge H^{-1/2}y,
H^{-1/2}z\wedge H^{-1/2}w\big).
$$
The \emph{trace} and the \emph{Ricci form} of $\Rm_H$ are given by
$\tr\Rm_H\coloneqq
\sum_{i<j}\Rm_H(e_i\wedge e_j,e_i\wedge e_j)$ and
$\operatorname{Ric}_{\Rm_H}(y,y)
\coloneqq\sum_i\Rm_H(e_i\wedge y,e_i\wedge y)$,
for any orthonormal basis $e_i$ of $T_pM$.
We write $|\cdot|$ for the Hilbert--Schmidt norm of a bilinear form
on $T_pM$ or $\Lambda^2T_pM$.
When $n=4$, the \emph{Pfaffian} of $\Rm_H$ is given by
$$
\Pf(\Rm_H)\coloneqq\frac12\Big((\tr\Rm_H)^2
-|{\operatorname{Ric}_{\Rm_H}}|^2+|\Rm_H|^2\Big).
$$
For $n=4$ and $H>0$, we have
\begin{equation}\label{eq:Pfour}
\detT(H)=\det H\,\Big(1+\frac{f_1(s)}{f(s)}\tr\Rm_H
+\frac{f_2(s)}{f(s)}\Pf(\Rm_H)\Big)
\end{equation}
wherever $f(s)>0$.
To see this, in an eigenbasis of $H$, divide each column in
$\Theta(I,H)$ by the corresponding eigenvalue. The unpaired
indices now contribute $1$. One pair gives the
corresponding sectional curvature of $\Rm_H$, and two
pairs give $\Pf(\Rm_H)$ after summing over
the three pairings, by Avez's formula for the Gauss--Bonnet
integrand in dimension four \cite{avez1963}.
These are all the terms in \eqref{eq:Theta}.

Since $K\leq0$, the sectional curvatures of $\Rm_H$ are
nonpositive, and so $\tr\Rm_H\leq0$. Thus the second term in the parentheses
in \eqref{eq:Pfour} is nonpositive. The last term, however, may
be positive, and has to be controlled by the second for
condition (i) of Theorem~\ref{thm:reduction} to hold:

\begin{lemma}\label{lem:disc}
Let $n=4$. Then,
wherever $f(s)>0$, $\Ou(\detT)$ consists of positive
definite matrices if and only if
\begin{equation}\label{eq:disc}
4f(s)f_2(s)\Pf(\Rm_H)
\leq f_1(s)^2(\tr\Rm_H)^2
\qquad\text{for every }H>0.
\end{equation}
\end{lemma}
\begin{proof}
Set $\alpha\coloneqq f_1(s)/f(s)$ and
$\beta\coloneqq f(s)f_2(s)/f_1(s)^2$.
By \eqref{eq:Pfour}, for $t>0$,
$$
\frac{\detT(tH)}{\det(tH)}
=1+\frac{\alpha\tr\Rm_H}{t^2}
+\frac{\beta\alpha^2\Pf(\Rm_H)}{t^4}.
$$
Suppose that $\Ou(\detT)$ consists of positive definite matrices.
If \eqref{eq:disc} fails, this expression is positive for all
$t>0$ and unbounded as $t\to0$, contrary to Lemma~\ref{lem:ratio}
since the ray lies in $\Ou(\detT)$. Conversely, \eqref{eq:disc}
gives $\detT(H)/\det H\leq(1+\alpha\tr\Rm_H/2)^2$. Along a
path in $\{\detT>0\}$ from a large multiple of $I$,
$-\alpha\tr\Rm_H$
starts below $2$ and cannot reach $2$ while $H>0$. Thus
$\detT(H)\leq\det H$ up to the first singular matrix, which
rules out such a matrix by continuity.
\end{proof}

So condition (i) reduces to a bound for the Pfaffian by the
square of the trace.

\subsection{The Pfaffian bound}\label{sec:curvop}
An \emph{algebraic curvature operator} on $\R^n$ is a symmetric bilinear
form $\Rm$ on $\Lambda^2\R^n$ which satisfies the first Bianchi
identity, i.e.,
$\Rm(x\wedge y,z\wedge w)+\Rm(y\wedge z,x\wedge w)
+\Rm(z\wedge x,y\wedge w)=0$. For instance, after identifying
$T_pM$ with $\R^n$ via an orthonormal basis, $\Rm_p$ and $\Rm_H$
are algebraic curvature operators. In this section $\Rm$ denotes
any such operator. Its \emph{sectional curvature}
is given by
$K_{\Rm}(x,y)\coloneqq\Rm(x\wedge y,x\wedge y)$ for
orthonormal vectors $x$, $y\in\R^n$, and its trace, Ricci form
$\operatorname{Ric}_{\Rm}$, and Pfaffian
are defined as in Section~\ref{sec:positivity}. 

For each unit vector $x\in\R^n$, let $J_x$ be the bilinear form on
$x^\perp$ given by
$J_x(y,z)\coloneqq\Rm(x\wedge y,x\wedge z)$.
For $\xi\in\Lambda^2\R^n$, let
$\iota_x\xi\in x^\perp$ be the contraction of $\xi$ with $x$,
given by
$\langle\iota_x\xi,y\rangle\coloneqq\langle\xi,x\wedge y\rangle$,
and set
$$
Q_x(\xi,\xi)\coloneqq(n+2)J_x(\iota_x\xi,\iota_x\xi)
-\operatorname{Ric}_{\Rm}(\iota_x\xi,\iota_x\xi).
$$
Let $\ave_{\S^{n-1}}$ denote the average over the unit sphere
$\S^{n-1}$ of $\R^n$. If $x_i$ are the coordinates of $x$ with respect
to an orthonormal basis of $\R^n$, then
\begin{equation}\label{eq:moment}
\ave_{\S^{n-1}}(x_ix_jx_kx_\ell)=
\frac{\delta_{ij}\delta_{k\ell}+\delta_{ik}\delta_{j\ell}
+\delta_{i\ell}\delta_{jk}}{n(n+2)}.
\end{equation}

\begin{lemma}\label{lem:average}
For every algebraic curvature operator $\Rm$ on $\R^n$,
$$
\Rm=\frac n6\,\ave_{\S^{n-1}}Q_x.
$$
\end{lemma}
\begin{proof}
Since both sides are algebraic curvature operators, it
suffices to evaluate them on $\xi=e_1\wedge e_2$. Set
$x_i\coloneqq\langle x,e_i\rangle$, $y\coloneqq\iota_x\xi
=x_1e_2-x_2e_1$, and $r_i\coloneqq\operatorname{Ric}_{\Rm}(e_i,e_i)$.
By symmetry, $\ave_{\S^{n-1}}\operatorname{Ric}_{\Rm}(y,y)=(r_1+r_2)/n$.
Furthermore, \eqref{eq:moment} yields, upon expanding $x\wedge y=x_1x\wedge e_2-x_2x\wedge e_1$,
$$
\ave_{\S^{n-1}}J_x(y,y)
=\frac{r_1+r_2+6K_{\Rm}(e_1,e_2)}{n(n+2)}.
$$
Thus $\ave_{\S^{n-1}}Q_x(\xi,\xi)=6K_{\Rm}(e_1,e_2)/n$.
\end{proof}

\begin{lemma}\label{prop:outer}
Let $\Rm$ be an algebraic curvature operator on $\R^4$
with $K_{\Rm}\leq0$. Then
$$
\Pf(\Rm)\leq\frac5{12}(\tr\Rm)^2.
$$
The constant is sharp.
\end{lemma}
\begin{proof}
Set $T\coloneqq\tr\Rm$ and
$r\coloneqq\operatorname{Ric}_{\Rm}$.
By Lemma~\ref{lem:average},
$\Rm=(2/3)\ave_{\S^3}Q_x$.
On $x\wedge x^\perp$ the restrictions of $\Rm$ and $Q_x$
are $J_x$ and $6J_x-r|_{x^\perp}$, respectively, and $Q_x$
vanishes on the orthogonal complement. So taking the inner product
of this formula with $\Rm$ and using $\ave_{\S^3}J_x=r/4$
yields
$
|r|^2+6|\Rm|^2=24\ave_{\S^3}|J_x|^2.
$
Since $K_{\Rm}\leq0$, $J_x$ is negative semidefinite, and so
$|J_x|^2\leq(\tr J_x)^2=r(x,x)^2$. Furthermore,
$24\ave_{\S^3}r(x,x)^2=4T^2+2|r|^2$ by \eqref{eq:moment}. Hence
$|r|^2+6|\Rm|^2\leq4T^2+2|r|^2$, and the definition of $\Pf(\Rm)$ yields
$$
\Pf(\Rm)\leq\frac5{12}(2T^2-|r|^2)
\leq\frac5{12}T^2,
$$
since $|r|^2\geq(\tr r)^2/4=T^2$.
To see that the constant is sharp, set
$\xi\coloneqq e_1\wedge e_2+e_3\wedge e_4$ and
$\Rm(\omega,\eta)\coloneqq
\langle{\ast}\omega,\eta\rangle-3\langle\xi,\omega\rangle
\langle\xi,\eta\rangle$, where $\ast$ is the Hodge star on
$\Lambda^2\R^4$.
The first term cancels the cyclic sum of the second in the Bianchi
identity, and $J_x(y,y)=-3\langle\iota_x\xi,y\rangle^2$. Thus
$r=-3I$, and equality holds in both inequalities above.
\end{proof}

\subsection{Proof of Proposition \texorpdfstring{\ref{prop:four}}{}}\label{sec:prooffour}
For $s<a^2/2$,
$$
\frac{f_1(s)}{f(s)}=\frac{a^2/2-s}{\gamma+1},\qquad
\frac{f(s)f_2(s)}{f_1(s)^2}
=\frac{\gamma+1}{\gamma+2}\leq\frac35,
$$
since $\gamma\leq1/2$. So \eqref{eq:disc} holds by
Lemma~\ref{prop:outer} applied to $\Rm_H$, whose sectional
curvatures are nonpositive.
For $s\geq a^2/2$ we have $\detT=\det$.
So condition (i) holds by Lemma~\ref{lem:disc}.

Since $f_1/f$ is bounded, the coefficients of $\detT(tI)$ at
$(p,v)\in TM$ are bounded uniformly for $p$ in a compact
subset of $M$ and all $v\in T_pM$.
Thus $tI\in\Ou(\detT)$ for all sufficiently large $t$. So
condition (ii) follows from
Lemma~\ref{lem:ratio} and $\nabla^2(d_o^2/2)\geq I$, which holds by
Hessian comparison \cite{lee2018}*{Thm.~11.7}.
For condition (iii) it suffices to check \eqref{eq:contraction} where
$V$ is singular, as we showed in Section~\ref{sec:contact}. Since $n=4$, the
following fact, which holds in all dimensions, completes the proof.

\begin{lemma}\label{lem:contraction}
For every weight, the inequality \eqref{eq:contraction} holds with
$V\coloneqq A$ and $W\coloneqq I-A$ wherever $A$ in
Lemma~\ref{lem:parametrization} has rank at most $3$.
\end{lemma}
\begin{proof}
At most one curvature pair can occur, since each pair requires
two independent horizontal vectors. In an oriented orthonormal
eigenbasis $Ae_i=y_i e_i$, each pair $i,j$ contributes
$$
t^2 f_1(s)\,K(e_i,e_j)\,y_i y_j\prod_{k\ne i,j}(1-y_k)
$$
to $\Theta(tA,I-A)$. These terms are nonincreasing for $t\geq0$
since $0\leq y_i\leq1$ and $K\leq0$. The term with no pairs
is constant.
\end{proof}

\begin{note}
Proposition~\ref{prop:four} does not extend to dimension five.
Indeed, for $n\geq5$ and any compactly supported weight, condition (iii)
implies that the Pfaffian of the restriction of $\Rm_p$ to $\Lambda^2E$ is
nonpositive for every $p\in M$ and every four-dimensional subspace
$E\subset T_pM$. In hyperbolic space of curvature $-1$ this Pfaffian is $3$.

To see this, suppose that $f(s)=0$ for $s\geq a^2/2$, and let $b>a$ and
$\epsilon>0$. Let $x_i$ be normal coordinates centered at $p$ whose first four
coordinate vectors span $E$ at $p$, and set
$$
u(x)\coloneqq\epsilon|x|^2+b\max_{j>4}|x_j|.
$$
Near $p$, $u$ is the maximum of the functions $\epsilon|x|^2\pm b\,x_j$, $j>4$,
which are $\Theta$-convex. Indeed, their Hessians at $p$ are $2\epsilon I$, and
their gradients have length greater than $a$ near $p$, where $\detT=\det$. Near
$(p,0)$, $\Sigma_u$ consists of the vectors
$\epsilon\nabla|x|^2+\sum_{j>4}c_j\nabla x_j$ over $\{x_5=\dots=x_n=0\}$, for small $c_j$. So it is smooth,
and its tangent space at $(p,0)$ has components $V$, $W$, where $V$ is the
orthogonal projection onto $E$, and $W=2\epsilon V+I-V$. By continuity,
\eqref{eq:contraction} holds at $(p,0)$. Letting $t=0$ and then $\epsilon\to0$
shows that the value of $f_2(0)W_2$ on the columns of $(V,I-V)$, which is the
product of $f_2(0)$ and the above Pfaffian, is nonpositive.
\end{note}

\begin{note}\label{note:euclidean}
Case (i) of Theorem~\ref{thm:main} extends to the product
$M^n=N\times\R^k$ of a four-dimensional Cartan--Hadamard manifold $N$
with a Euclidean space. To see this, let $f$ be a weight of
Proposition~\ref{prop:four}, with $c$ determined by
\eqref{eq:normalization} in dimension $n$, and $\Omega'$ be the
projection of $\Omega$ into $N$. For $w\in\R^k$ and $x\in\Omega'$, let
$h_w(x)$ be the minimum of $-\langle w,y\rangle$ over
$(x,y)\in\Omega$. By \eqref{eq:support}, the projection
$((x,y),(v,w))\mapsto(x,v)$ maps the slice of $\Sigma_\Omega$ with
fixed $w$ onto $\Sigma_{h_w}$. Furthermore, if $|w|<a$, then
$f(s+|w|^2/2)$ is a constant multiple of the weight of
Proposition~\ref{prop:four} with $a$ replaced by $\sqrt{a^2-|w|^2}$. So
applying \eqref{eq:budget} to $h_w$ in $N$, and integrating over $w$,
yields \eqref{eq:tcc} by the coarea formula, Lemma~\ref{lem:exp}, and
Proposition~\ref{lem:distance}.

If equality holds in \eqref{eq:tcc}, then it holds in the above
inequalities for almost every $w$. Letting $w\to0$ yields
$\G(\Omega')=|\S^3|$ by Lemma~\ref{lem:continuity}. So $K\equiv0$ on
$\Omega'$ by Lemma~\ref{lem:body}, and hence on $\Omega$. The same
slicing argument extends the results of Section~\ref{sec:appendix} to
these products.
\end{note}

\section{Nonpositive Cosectional Curvature}\label{sec:criterion}

Here we establish a criterion for the total curvature inequality
\eqref{eq:tcc}, and its case of equality, in terms of the curvature
operator $\Rm$ of $M$ (Theorem~\ref{thm:criterion}).
A bivector $\xi\in\Lambda^2T_pM$ is \emph{simple} if
$\xi=v\wedge w$ for some $v$, $w\in T_pM$. Following Petrunin
\cite{petrunin2022b}, see also
\cite{lebedeva-matveev-petrunin-shevchishin2015}, we say that $M$ has
\emph{nonpositive cosectional curvature} if at each $p\in M$ there
are simple bivectors $\xi_k$ and $\kappa_k\geq0$ such that
$$
-K(X,Y)=\sum_k\kappa_k\langle\xi_k,X\wedge Y\rangle^2
$$
for all orthonormal $X$, $Y\in T_pM$. Equivalently,
$-\Rm_p=\sum_k\kappa_k\,\xi_k\otimes\xi_k$, where $\xi\otimes\xi$
denotes the bilinear form
$\langle\xi,\cdot\rangle\langle\xi,\cdot\rangle$ on $\Lambda^2T_pM$.
For $n\geq4$ this condition is strictly stronger than $K\leq0$.
Petrunin showed that Riemannian manifolds
which are Lipschitz limits of same-dimensional Euclidean polyhedral
spaces of nonpositive curvature have this property
\cite{petrunin2022b}*{Thm.~3.1}.

\begin{theorem}\label{thm:criterion}
If $M$ has nonpositive cosectional curvature, then \eqref{eq:tcc}
holds for every convex hypersurface $\Gamma$ in $M$, with equality
if and only if $K\equiv0$ on $\Omega$.
\end{theorem}

To prove Theorem~\ref{thm:criterion}, we verify the conditions of
Theorem~\ref{thm:reduction} for the Gaussian weight. First we
obtain $\detT$ by applying differential operators to the determinant, which
yields a polynomial $\mathcal P_p$ on Hermitian operators
(Lemma~\ref{lem:Pp}). Then we show that these operators preserve
hyperbolicity, and so $\mathcal P_p$ is
hyperbolic  (Lemma~\ref{lem:squares}).
It follows that $\Ou(\detT)$ is a convex set of positive definite
operators (Lemma~\ref{lem:cone}), which yields conditions (i) and
(ii). Finally, convexity allows us to smooth the maximum of
$\Theta$-convex functions, which yields condition (iii)
(Lemma~\ref{lem:hypcontraction}).

Hyperbolic polynomials originate in G\aa rding's work on hyperbolic
differential equations; see \cite{garding1959}. The convexity of
their cones is fundamental in the theory of fully nonlinear elliptic
equations \cite{caffarelli-nirenberg-spruck1985}, where they play
the same role as the sets $\Ou(\detT)$ do here. The
hyperbolicity of $\mathcal P_p$ belongs to the theory of stable
polynomials \cite{wagner2011}, and is closely related to the work of
Marcus, Spielman, and Srivastava
\cite{marcus-spielman-srivastava2015} on mixed characteristic
polynomials; see Note~\ref{note:stable}.

To construct $\mathcal P_p$, write $-\Rm_p=\sum_{k=1}^\ell
\kappa_k\,\xi_k\otimes\xi_k$, with $\kappa_k>0$ and unit simple
bivectors $\xi_k$. Let $B_k$ be the orthogonal projection of $T_pM$ onto the
plane of $\xi_k$. For a polynomial $Q$ on the operators $Z$ on
$T_pM\otimes\CC$, let $\partial_kQ(Z)$ be the derivative of $Q(Z+sB_k)$ with
respect to $s$ at $s=0$. For Hermitian $Z$ and $t\in\R$, set
\begin{equation}\label{eq:F}
\mathcal P_p(Z,t)\coloneqq
\prod_{k=1}^\ell\Big(1-\frac{\kappa_kt^2}{2}\,\partial_k^2\Big)\det Z.
\end{equation}

\begin{lemma}\label{lem:Pp}
For the Gaussian weight, $\detT(H)=\mathcal P_p(H,1)$ for all symmetric
operators $H$ on $T_pM$. Furthermore, $\mathcal P_p$ is a real polynomial,
homogeneous of degree $n$ and even in $t$, with
$\mathcal P_p(Z,0)=\det Z$. It does not depend on the choice of
$\xi_k$, and its coefficients depend continuously on $p$.
\end{lemma}
\begin{proof}
Since $B_k$ has rank two, $\frac12\partial_k^2\det Z$ is the sum, over all pairs
$i<j$, of the determinants obtained from $\det Z$ by replacing the rows $i$ and
$j$ with those of $B_k$. The rows of $B_k$ are the one-forms
$b_{ki}\coloneqq\langle B_k\,\cdot,e_i\rangle$, which satisfy
$b_{ki}\wedge b_{kj}=\langle\xi_k,e_i\wedge e_j\rangle
\langle\xi_k,\cdot\rangle$.
So $-\sum_k\kappa_k\,b_{ki}\wedge b_{kj}=\Omega_{ij}$
at $p$. Expand \eqref{eq:F}, writing determinants as wedge products of
their rows. Then each pair $i,j$ contributes
$t^2\Omega_{ij}$, with no restriction on the other
pairs, since a repeated choice of $k$ gives zero. The unpaired
indices contribute the rows of $Z$, which are the one-forms
$\langle H\cdot,e_i\rangle$ when $Z=H$. For $t=1$ this gives
precisely \eqref{eq:P}, by \eqref{eq:W} and \eqref{eq:Theta}, since
$f_k=f$. The other claims follow from the same expansion, except
that $\mathcal P_p$ is real, which holds since $\det(Z+sB_k)$ is real
for Hermitian $Z$ and $s\in\R$.
\end{proof}

A homogeneous polynomial $P$ on a real vector space is
\emph{hyperbolic} with respect to a vector $v$ if $P(v)>0$, and for
every vector $w$ all roots of $z\mapsto P(w+zv)$ are real.
By Lemma~\ref{lem:Pp}, $\mathcal P_p$ is a homogeneous polynomial on
the real vector space of pairs $(Z,t)$, with $\mathcal P_p(I,0)=1$.
So $\mathcal P_p$ is hyperbolic with respect to $(I,0)$ if all roots of
$z\mapsto\mathcal P_p(Z+zI,t)$ are real for every $(Z,t)$.
This is the case for the determinant, and is preserved by the operators in
\eqref{eq:F}:

\begin{lemma}\label{lem:squares}
$\mathcal P_p$ is hyperbolic with respect to $(I,0)$ for all $p\in M$.
\end{lemma}
\begin{proof}
For an operator $Z$ on $T_pM\otimes\CC$, let
$\operatorname{Im} Z\coloneqq(Z-Z^*)/(2i)$, where $Z^*$ denotes
the conjugate transpose of $Z$. Suppose that a polynomial $Q$ does not vanish
where $\operatorname{Im}Z>0$. Then neither does $Q+c\,\partial_kQ$ for $c\in\R$.
Indeed, fix such a $Z$ and set $q(s)\coloneqq Q(Z+sB_k)$. If
$\operatorname{Im}s\geq0$, then
$\operatorname{Im}(Z+sB_k)\geq\operatorname{Im}Z>0$, and so $q(s)\neq0$. Thus all roots $s_i$ of
$q$ have negative imaginary part. Hence so does $q'(0)/q(0)=-\sum_i1/s_i$,
unless $q$ is constant. So $q(0)+c\,q'(0)\neq0$, as claimed.
Since $\det Z\neq0$ where $\operatorname{Im}Z>0$, and
$$
1-\frac{\kappa_kt^2}{2}\,\partial_k^2=
\Big(1-t\sqrt{\kappa_k/2}\;\partial_k\Big)
\Big(1+t\sqrt{\kappa_k/2}\;\partial_k\Big),
$$
it follows that the polynomial in \eqref{eq:F} does not vanish where
$\operatorname{Im}Z>0$, for all $t\in\R$.
Replacing $Z$ by $Z+zI$ with $Z$ Hermitian shows that
$\mathcal P_p(Z+zI,t)$ has no roots in the upper half-plane.
Its coefficients are real,
so all its roots are real.
\end{proof}

The \emph{hyperbolicity cone} $\Lambda$ of a polynomial
$P$ which is hyperbolic with respect to $v$ is
the set of vectors $w$ such that all roots of
$z\mapsto P(w+zv)$ are negative. By
G\aa rding's theorem \cite{garding1959}, $\Lambda$ is an open convex
cone, which coincides with the component of $\{P>0\}$ that contains
$v$.
Let $\Lambda_p$ denote the hyperbolicity cone of $\mathcal P_p$ with respect
to $(I,0)$. It determines $\Ou(\detT)$ as follows.

\begin{lemma}\label{lem:cone}
If $(Z,t)\in\Lambda_p$, then $Z>0$, and $(Z,0)\in\Lambda_p$ if
and only if $Z>0$. Furthermore,
$\Ou(\detT)=\{H\mid(H,1)\in\Lambda_p\}$.
\end{lemma}
\begin{proof}
Since $\mathcal P_p(Z,0)=\det Z$, we have $(Z,0)\in\Lambda_p$ if and
only if $Z>0$. Since $\mathcal P_p$ is even in $t$, if $(Z,t)\in\Lambda_p$,
then $(Z,-t)\in\Lambda_p$. By convexity $(Z,0)\in\Lambda_p$,
which gives the first claim.
The slice $\{H\mid(H,1)\in\Lambda_p\}$ is convex, lies in
$\{\detT>0\}$ and contains $sI$ for large $s$. Hence it lies
in $\Ou(\detT)$. Conversely, the lift of $\Ou(\detT)$ by
$H\mapsto(H,1)$ is connected, lies in $\{\mathcal P_p>0\}$ and meets
$\Lambda_p$, so it lies in $\Lambda_p$.
\end{proof}

Lemma~\ref{lem:cone} yields condition (i) of
Theorem~\ref{thm:reduction}: if $H\in\Ou(\detT)$, then
$(H,1)\in\Lambda_p$, and so $H>0$. Furthermore,
since $\Ou(\detT)$ is independent of $v$ and contains all
sufficiently large multiples of $I$, condition (ii)
follows from Hessian comparison
$\nabla^2(d_o^2/2)\geq I$ and Lemma~\ref{lem:ratio}. Indeed,
on each compact set the coefficients of $\detT$ are bounded,
so the multiples can be chosen uniformly there.

It remains to establish condition (iii).
By Lemma~\ref{lem:cone} the pairs $(v,H)$ with
$H\in\Ou(\detT)$ form a convex set at each $p$. This allows
us to smooth a finite maximum directly. We give the argument in
a form that will also apply in Section~\ref{sec:symmetric}.

\begin{lemma}\label{lem:hypcontraction}
Let $\Theta$ be given by \eqref{eq:Theta} for any weight and
forms $W_k$ as in \eqref{eq:dW}. Suppose
that properties \textup{(i)} and \textup{(ii)}
of Theorem~\ref{thm:reduction} hold and the set of pairs $(v,H)$
with $H\in\Ou(\detT)$ is convex at each $p$. Then property
\textup{(iii)} holds as well.
Furthermore, for each $t\geq0$,
$$
0\leq\Theta(V,W+tV)\leq f(s)\det(W+tV)
$$
almost everywhere on $\Sigma_{\ol u}$ over $B_R(o)$ for the envelopes of
Section~\ref{sec:envelope}.
\end{lemma}
\begin{proof}
Suppose $u=\max_i u_i$ for finitely many smooth $\Theta$-convex functions $u_i$. For $\epsilon>0$ set
$
u_\epsilon\coloneqq\epsilon\log\sum_i e^{u_i/\epsilon}
$,
$
a_i\coloneqq e^{(u_i-u_\epsilon)/\epsilon}.
$
Then $\sum_i a_i=1$, $\nabla u_\epsilon=\sum_i a_i\nabla u_i$, and
$$
\nabla^2u_\epsilon=\sum_i a_i\nabla^2u_i+
\frac1\epsilon\sum_i a_i\,d(u_i-u_\epsilon)\otimes d(u_i-u_\epsilon).
$$
Thus $u_\epsilon$ is $\Theta$-convex by convexity of
the above set and Lemma~\ref{lem:ratio}. So
\eqref{eq:contraction} holds on its gradient graph, as shown
in Section~\ref{sec:contact}. The inequalities in the second assertion
also hold there, by \eqref{eq:regular} and
Lemma~\ref{lem:ratio}.

For $m$ branches, $0\leq u_\epsilon-u\leq\epsilon\log m$.
Hence these inequalities pass to $\Sigma_u$ by
Lemma~\ref{lem:continuity}. For \eqref{eq:contraction} apply the
lemma to the forms $(V,W)\mapsto\Theta(tV,W)-\Theta(V,W)$, first
for rational $t$ and then use continuity in $t$.

So (iii) holds. The second assertion follows by applying
Lemma~\ref{lem:continuity} on $\ol B_R(o)$ to the approximating
sequence in Lemma~\ref{lem:envelope}, with compactly supported
nonnegative multiples of the corresponding forms. This does not require the
envelope to be finite in $B_R(o)$.
\end{proof}

Thus Lemma~\ref{lem:hypcontraction} yields condition (iii), and
Theorem~\ref{thm:reduction} gives \eqref{eq:tcc}. The case of
equality follows from Lemma~\ref{lem:body}, which completes the
proof of Theorem~\ref{thm:criterion}.

\begin{note}\label{note:stable}
The mixed characteristic polynomials of Marcus,
Spielman, and Srivastava \cite{marcus-spielman-srivastava2015}
are also obtained by applying products of differential operators to
determinants, and their roots are real for similar reasons.
Differential operators which preserve stability were characterized by Borcea and
Br\"and\'en \cite{borcea-branden2010}. The nonvanishing of a polynomial
where $\operatorname{Im}Z>0$ is the matrix analogue of stability
\cite{wagner2011}, known
on symmetric matrices as psd-stability \cite{jorgens-theobald2018}.
When the $\xi_k$ are wedges of pairs of vectors of a fixed
orthonormal basis and $Z$ is diagonal in this basis, $\mathcal P_p$
is a multivariate matching polynomial, whose stability is a
theorem of Heilmann and Lieb \cite{heilmann-lieb1972}.
\end{note}

\section{Conformally Flat and Pinched Manifolds}\label{sec:pinched}

Here we prove cases (ii) and (iii) of Theorem~\ref{thm:main}, by
showing that the hypothesis of Theorem~\ref{thm:criterion} holds in
these cases:

\begin{proposition}\label{prop:cosectional}
$M$ has nonpositive cosectional curvature if $n\leq3$, $M$ is
locally conformally flat, or
$K_{\max}(p)\leq\frac{n-2}{n+1}K_{\min}(p)$ for every $p\in M$.
Furthermore, this property is preserved by Riemannian products.
\end{proposition}

Theorem~\ref{thm:criterion} and Proposition~\ref{prop:cosectional}
also yield the claim for products in Theorem~\ref{thm:main} which do
not involve case (iv).
Other examples of manifolds with nonpositive cosectional
curvature include complex hyperbolic spaces.
First we establish a criterion for nonpositive cosectional
curvature in terms of the Ricci curvature $\operatorname{Ric}$ of
$M$, using Lemma~\ref{lem:average}.

\begin{lemma}\label{lem:pinching}
Suppose that
$
(n+2)K(x,y)\leq\operatorname{Ric}(y,y)
$
for all orthonormal $x$, $y\in T_pM$, $p\in M$. Then $M$ has
nonpositive cosectional curvature.
In particular, this holds if
$K_{\max}(p)\leq\frac{n-2}{n+1}K_{\min}(p)$ for every $p\in M$.
\end{lemma}
\begin{proof}
Let $J_x$ and $Q_x$ be as in Section~\ref{sec:curvop} for
$\Rm\coloneqq\Rm_p$.
Since $(n+2)J_x-\operatorname{Ric}\leq0$ on $x^\perp$
by hypothesis, diagonalizing this form shows that
$-Q_x$ is a sum of nonnegative multiples of
$(x\wedge y)\otimes(x\wedge y)$.
Since the convex hull of the compact set of forms
$-Q_x$ is compact and consists of sums of nonnegative multiples of
forms $\xi\otimes\xi$ with $\xi$ simple, Lemma~\ref{lem:average}
yields that $-\Rm_p$ is a sum of this type.
Under the pinching condition, for orthonormal
$x$, $y\in T_pM$ we have
$$
\operatorname{Ric}(y,y)\geq K(x,y)+(n-2)K_{\min}(p)
\geq(n+2)K(x,y).
$$
\end{proof}

\begin{proof}[Proof of Proposition~\ref{prop:cosectional}]
If $n\leq3$, then every element of $\Lambda^2T_pM$ is simple. So,
since $K\leq0$, $\Rm_p$ is negative semidefinite, and $-\Rm_p$ has
the required form by the spectral theorem.
The pinching condition is covered by Lemma~\ref{lem:pinching}.
Suppose that $M$ is locally conformally flat and $n\geq4$.
Since the Weyl tensor of $M$ vanishes, $\Rm_p$ is
diagonalized by the bivectors $e_i\wedge e_j$, $i<j$, for any
orthonormal basis $e_i$ of eigenvectors of the Ricci tensor of $M$
at $p$. So $-\Rm_p$ is the sum of the forms
$-K(e_i,e_j)\,(e_i\wedge e_j)\otimes(e_i\wedge e_j)$, as desired.
Finally, the curvature
operator of a product is the sum of the curvature operators of its
factors.
\end{proof}

\begin{note}
For even $n\geq4$, the pinching constant in
Proposition~\ref{prop:cosectional} is sharp as a pointwise
algebraic criterion for nonpositive cosectional curvature.
Indeed, let $J$ be an orthogonal complex structure on $\R^n$,
and identify $\omega(x,y)\coloneqq\langle Jx,y\rangle$ with
a bivector. For $0<\delta<(n-2)/(n+1)$, set
$$
\Rm_\delta\coloneqq
-I+\frac{1-\delta}{3}(J\wedge J+2\omega\otimes\omega),
$$
where $(J\wedge J)(x\wedge y)=Jx\wedge Jy$.
This operator satisfies the first Bianchi identity and has
sectional curvatures
$K_\delta(x,y)=-1+(1-\delta)\langle Jx,y\rangle^2$
for orthonormal $x,y$. Thus $-1\leq K_\delta\leq-\delta$.
On the other hand, $|\omega|^2=n/2$ and
$(J\wedge J)\omega=\omega$, so
$$
\Rm_\delta\omega
=\frac{n-2-(n+1)\delta}{3}\,\omega.
$$
The eigenvalue is positive. Hence $\Rm_\delta$ is not
negative semidefinite and cannot have nonpositive
cosectional curvature. This proves the asserted algebraic
sharpness, but does not establish sharpness of the pinching
constant for \eqref{eq:tcc}.
\end{note}

\section{Symmetric Spaces}\label{sec:symmetric}

Here we establish case (iv) of Theorem~\ref{thm:main}, together
with the claim for products. We start by constructing a Thom form on
each symmetric space of complex type, by pulling back a holomorphic
volume form from the complexification of its tangent space at a
point (Section~\ref{sec:complextype}). The exterior products of this form
with the forms $W_k$ of Section~\ref{sec:thom} yield a Thom form which
satisfies the conditions of Theorem~\ref{thm:reduction} on the
product of a manifold of nonpositive cosectional curvature with a
symmetric space of complex type (Section~\ref{sec:productform}).
Then we show that the total curvature of a convex body in a totally
geodesic submanifold coincides, up to a dimensional constant, with
its total curvature in the ambient manifold
(Section~\ref{sec:geodesic}). Since every symmetric Cartan--Hadamard
manifold is a totally geodesic submanifold of a symmetric space of
complex type, this yields \eqref{eq:tcc}, and its case of equality
(Section~\ref{sec:symcase}).

\subsection{A Thom form on symmetric spaces of complex type}\label{sec:complextype}
Let $\mathfrak u$ be a compact
semisimple Lie algebra, with an inner product
$\langle\cdot,\cdot\rangle$ which is invariant under the adjoint
representation, $G$ be the simply connected complex Lie group with
Lie algebra $\mathfrak u\otimes\CC$, and $U\subset G$ be the
connected subgroup with Lie algebra $\mathfrak u$. Then $G/U$ is a symmetric
Cartan--Hadamard manifold, whose tangent space at the base point
$o$ is identified with $i\mathfrak u$, and thus with $\mathfrak u$.
Under this identification, the metric of $G/U$ at $o$ is given by
$\langle\cdot,\cdot\rangle$, and its curvature by
$R(X,Y)Z=[[X,Y],Z]$ \cite{helgason2001}. We say that a
Cartan--Hadamard manifold is a symmetric space
\emph{of complex type} if it is isometric to the Riemannian product
of a symmetric space $G/U$ with a Euclidean space
$\R^k$, $k\geq0$.

Write $\widehat N:=G/U$ and set
$d\coloneqq\dim\widehat N$. For $g\in G$ and $X\in\mathfrak u$
set
$$
g_*X\coloneqq\left.\frac{d}{dt}\right|_{t=0}g\exp(itX)U\in T_{gU}\widehat N.
$$
Thus $g_*$ identifies $\mathfrak u$ isometrically with $T_{gU}\widehat N$.
Let $\operatorname{Ad}_g$ denote the differential at the identity
of conjugation by $g$, and define
$$
\tau\colon T\widehat N\to\mathfrak u\otimes\CC,\qquad
\tau(g_*v)\coloneqq\operatorname{Ad}_g v.
$$
This is well defined since $(gh)_*v=g_*(\operatorname{Ad}_h v)$
for $h\in U$. Furthermore, $\operatorname{Ad}_g$ preserves the
complex bilinear extension of the inner product of $\mathfrak u$,
by invariance under $U$ and complex linearity of the Lie bracket.
Thus $\det\operatorname{Ad}_g=1$ by connectedness. In the frame $g_*$ we have
$$
d\tau_{g_*v}(X,W)=\operatorname{Ad}_g\big(W-i[v,X]\big),
$$
where $X$ and $W$ are the horizontal and vertical components
respectively. Indeed, $g\exp(itX)$ gives a parallel frame along
the geodesic $g\exp(itX)U$ \cite{helgason2001}. Thus it suffices
to differentiate $\operatorname{Ad}_{g\exp(itX)}(v+tW)$ at $t=0$.

Let $\tau_j$ be the components of $\tau$ in a fixed oriented orthonormal
basis of $\mathfrak u$, extended to a complex basis, and set
$\Psi\coloneqq\re\big(d\tau_1\wedge\dots\wedge d\tau_d\big)$.
Then $\Psi$ is closed, and $\Psi(0,W)=\det W$ since
$\det\operatorname{Ad}_g=1$. Also $ds\wedge\Psi=0$ since
$2s=|v|^2=\sum_j \tau_j^2$. Thus 
$$
\Theta\coloneqq f(s)\Psi=f(s)\re\big(d\tau_1\wedge\dots\wedge d\tau_d\big)
$$ is a
Thom form on $T\widehat N$ for every weight $f$ of
Section~\ref{sec:thom} in dimension $d$.
In particular, for the Gaussian weight $\Theta$ is the real part of
the pullback under $\tau$ of the holomorphic form
$$
(2\pi)^{-d/2}\exp\left(-\frac12\sum_j z_j^2\right)
dz_1\wedge\dots\wedge dz_d
$$
on $\mathfrak u\otimes\CC$, where $z_j$ are the corresponding
complex coordinates. For a Euclidean factor we simply append its
fibre coordinates to $\tau$ and extend the bracket by zero. Thus
the same construction applies to every $\widehat N$ of complex type.

\subsection{The form on a product}\label{sec:productform}
Let $M$ have nonpositive cosectional curvature, $\widehat N$ be of complex
type, and $n\coloneqq\dim(M\times\widehat N)$. We allow $M$ to be a point.
On $T(M\times\widehat N)=TM\times T\widehat N$ set $W_k\coloneqq W_k^M\wedge\Psi$,
where $W_k^M$ are the forms of \eqref{eq:W} on $TM$, and pullbacks
by the projections are understood. For a point take $W_0^M=1$
and $W_k^M=0$ for $k>0$. With $s_M$ and $s_{\widehat N}$ denoting half the
squared fibre lengths on the two factors, we have $s=s_M+s_{\widehat N}$.
Since $d\Psi=0$ and $ds_{\widehat N}\wedge\Psi=0$, the first two
identities in \eqref{eq:dW} hold.
Furthermore, $\delta_r^*\Psi=r^d\Psi$ by linearity of $\tau$ on
each fibre. So $\delta_r^*W_k=r^{n-2k}W_k$.
Also $W_0(0,W)=\det W$, since
$\det\operatorname{Ad}_g=1$. Thus the forms $W_k$ are as in
\eqref{eq:dW}.
Let $\Theta$ be the corresponding form \eqref{eq:Theta} on
$T(M\times\widehat N)$. When $M$ is a point, $\Theta=f(s)\Psi$ as
above. For the Gaussian weight,
$\Theta$ is the exterior product of the Gaussian Thom forms
on the two factors, since $f_k=f$.

For $p=(x,y)$ and $v=(u,w)\in T_p(M\times\widehat N)$, write
$\operatorname{ad}_w$ for the skew symmetric operator which is zero
on $T_xM$ and sends $X$ to $[w,X]$ on $T_y\widehat N$ in the frame above.
This operator is independent of the choice of frame since the
adjoint action of $U$ preserves the bracket. In particular
$i\operatorname{ad}_w$ is Hermitian.

\begin{lemma}\label{lem:productform}
The form $\Theta$ satisfies the
hypotheses of Theorem~\ref{thm:reduction} for the Gaussian weight,
and for every weight when $M$ is a point. Furthermore the set of
pairs $(v,H)$ with $H\in\Ou(\detT)$ is convex at each $p$.
When $M$ is a point, $H\in\Ou(\detT)$ if and only if
$H-i\operatorname{ad}_w>0$.
\end{lemma}
\begin{proof}
Extend the projections $B_k$ of Section~\ref{sec:criterion}
at $x$ by zero on $T_y\widehat N$, and define $\mathcal P_p$ by \eqref{eq:F} on
Hermitian operators on $T_p(M\times\widehat N)\otimes\CC$. Then for the
Gaussian weight
$$
\detT(H)=\mathcal P_p(H-i\operatorname{ad}_w,1).
$$
Indeed, the same expansion as in \eqref{eq:F} gives the curvature
pairs on $M$. The rows belonging to $\widehat N$ are those of
$H-i\operatorname{ad}_w$ by the formula for $d\tau$ and
$\det\operatorname{Ad}_g=1$. Taking the real part has no effect
since the determinants are real. As in
Section~\ref{sec:criterion}, the coefficients of $\mathcal P_p$ depend
continuously on $p$, independently of the choice of the $\xi_k$.
If $M$ is a point, the formula
reduces to $\detT(H)=\det(H-i\operatorname{ad}_w)$ for every
weight, including where $f(s)=0$ by the above convention.

Lemma~\ref{lem:squares} holds for this $\mathcal P_p$ with the same
proof, since each $B_k$ is still positive
semidefinite. Let $\Lambda_p$ be the
hyperbolicity cone of $\mathcal P_p$ with respect to $(I,0)$. Then the
first assertion of Lemma~\ref{lem:cone} holds with the same proof.
Consequently
$$
H\in\Ou(\detT)\quad\Longleftrightarrow\quad
(H-i\operatorname{ad}_w,1)\in\Lambda_p.
$$
Indeed the set on the right is convex in $H$, lies in
$\{\detT>0\}$, and contains all sufficiently large multiples of
$I$. Conversely the image of $\Ou(\detT)$ is connected in
$\{\mathcal P_p>0\}$ and meets $\Lambda_p$. Hence the set of pairs in the
lemma is convex.
When $M$ is a point, $\mathcal P_p(Z,t)=\det Z$.
So $(Z,t)\in\Lambda_p$ if and only if $Z>0$,
which yields the last claim.
Also $H-i\operatorname{ad}_w>0$ implies $H>0$
by testing on real vectors, which proves (i).

To verify condition (ii), fix $o\in M\times\widehat N$ and let
$v\coloneqq\nabla(d_o^2/2)(p)$. We claim that
$$
\nabla^2(d_o^2/2)(p)-i\operatorname{ad}_w>0.
$$
Indeed, $d_o^2/2$ is the sum of the corresponding functions on
the two factors. On $M$ the claim follows from Hessian comparison.
On $\widehat N$ put $A\coloneqq i\operatorname{ad}_w|_{T_y\widehat N}$. Along the geodesic in $\widehat N$ from the
second component of $o$ to $y$, parametrized on $[0,1]$, the
curvature operator in the Jacobi equation is
$R(\cdot,w)w=-A^2$ in a parallel frame. Thus the Jacobi fields
with initial data $(0,I)$ are given by $\sinh(tA)/A$. Their value
and derivative at $t=1$ give
$$
\nabla^2(d_o^2/2)|_{T_y\widehat N}-A
=\big(\cosh A-\sinh A\big)\frac{A}{\sinh A}
=e^{-A}\frac{A}{\sinh A}>0,
$$
where $A/\sinh A$ has value one on the kernel of $A$. This proves
the claim.
Thus $(\nabla^2(d_o^2/2)-i\operatorname{ad}_w,0)\in\Lambda_p$.
Since $\Lambda_p$ is open, by compactness we may replace $0$ by $1/\lambda$
on any given compact set for all sufficiently large $\lambda$,
since the roots defining $\Lambda_p$ depend continuously on the
coefficients. Multiplying by $\lambda$ proves (ii). Condition (iii)
now follows from Lemma~\ref{lem:hypcontraction}.
\end{proof}

\subsection{Totally geodesic submanifolds}\label{sec:geodesic}
In this subsection $M$ again denotes an arbitrary Cartan--Hadamard
manifold of dimension $n$.
A convex hypersurface $\Gamma$ in a totally geodesic submanifold
$N$ of $M$ of dimension $m<n$ bounds a convex set in $N$ which has no interior points
in $M$. We show that, as the parallel hypersurfaces of this set in
$M$ collapse onto it, their total curvature converges to a constant
multiple of the total curvature of $\Gamma$ in $N$
(Lemma~\ref{lem:descent}), which generalizes
\cite{ghomi-spruck2022-isoperimetric}*{Prop.~3.3}, and study the case of equality
(Lemma~\ref{lem:conormal}). A complete totally geodesic submanifold
$N$ of $M$ is a Cartan--Hadamard manifold, and convex subsets of
$N$ are convex in $M$. We let $\G_N$ denote total curvature in
$N$. Furthermore, we let $\Sigma^N_\Omega\subset TN$ be the subgradient
graph in $N$ of the function $0$ on $\Omega$, and $f_N$ be the
Gaussian weight in dimension $m$, i.e.,
$f_N(s)\coloneqq(2\pi)^{-m/2}e^{-s}$.

\begin{lemma}\label{lem:descent}
Let $N$ be a complete totally geodesic submanifold of $M$, of
dimension $m<n$, and $\Gamma$ be a convex hypersurface of $N$.
Then
$$
\frac{\G(\Omega)}{|\S^{n-1}|}=
\frac{\G_N(\Omega)}{|\S^{m-1}|}.
$$
Furthermore, let $f$ be the Gaussian weight. If $(p,v)$ lies in the
support of the measure $f_N(s)\,\theta_1\wedge\dots\wedge\theta_m$
on $\Sigma^N_\Omega$, then $(p,v+z)$ lies in the support of the
measure $f(s)\,\theta_1\wedge\dots\wedge\theta_n$ on
$\Sigma_\Omega$, for every $z\in T_pM$ orthogonal to $T_pN$.
\end{lemma}
\begin{proof}
Since $\exp_p^{-1}(\Omega)\subset T_pN$ for $p\in\Omega$, a point
$(p,v+z)$, with $v\in T_pN$ and $z$ orthogonal to $T_pN$, belongs to
$\Sigma_\Omega$ if and only if $(p,v)\in\Sigma^N_\Omega$. Let $w_j$ be an
orthonormal frame for the normal bundle of $N$ on an open set
$Y\subset N$. Then
$$
\big((p,v),c\big)\longmapsto\Big(p,v+\sum_jc_jw_j(p)\Big)
$$
parametrizes the part of $\Sigma_\Omega$ over $Y$ by the product of
the part of $\Sigma^N_\Omega$ over $Y$ with $\R^{n-m}$. Since $N$ is
totally geodesic, the covariant derivatives of $w_j$ along $N$ are
orthogonal to $N$. So, with respect to an orthonormal basis of
$T_pM$ which begins with a basis of $T_pN$, the vertical components
of the tangent vectors of this parametrization form a matrix
$\left(\begin{smallmatrix}W&0\\\ast&I\end{smallmatrix}\right)$,
where $W$ is formed by the vertical components of the tangent
vectors of $\Sigma^N_\Omega$. Hence $\theta_1\wedge\dots\wedge\theta_n$
pulls back to
$\pm\theta_1\wedge\dots\wedge\theta_m\wedge dc_1\wedge\dots\wedge dc_{n-m}$.
Furthermore, if $f$ is the Gaussian weight, then
$f(|v+z|^2/2)=f_N(|v|^2/2)\,(2\pi)^{-(n-m)/2}e^{-|c|^2/2}$ for
$z=\sum_jc_jw_j(p)$. The forms
$f(s)\,\theta_1\wedge\dots\wedge\theta_n$ and
$f_N(s)\,\theta_1\wedge\dots\wedge\theta_m$ are nonnegative on
$\Sigma_\Omega$ and $\Sigma^N_\Omega$ respectively, by
Lemma~\ref{lem:exp}. So the measure induced by the former is
the product of the measure induced by the latter with the standard
Gaussian measure on the normal spaces of $N$. This yields the
second claim. Furthermore, by Fubini's theorem, the integrals of
these forms coincide. So the first claim follows from
Proposition~\ref{lem:distance}, applied in $M$ and in $N$.
\end{proof}

\begin{lemma}\label{lem:conormal}
Let $N$, $\Gamma$, $\Omega$ be as in Lemma~\ref{lem:descent}, with
$\G_N(\Omega)=|\S^{m-1}|$, and suppose that $\Theta$ has properties
(i), (ii), and (iii) of Theorem~\ref{thm:reduction}, where $f$ is the
Gaussian weight. Let $\ol u$ be as in Lemma~\ref{lem:equality}.
Then $\ol u=0$ on $\Omega$ and $\ol u=+\infty$ off $N$.
\end{lemma}
\begin{proof}
By Lemma~\ref{lem:descent}, $\G(\Omega)=|\S^{n-1}|$.
Thus $\ol u=0$ on $\Omega$ by Lemma~\ref{lem:equality}.
By Proposition~\ref{lem:distance} in $N$, the support of the
corresponding measure on $\Sigma^N_\Omega$ contains some $(b,0)$,
since $\G_N(\Omega)>0$.
So by Lemma~\ref{lem:descent} the support in $\Sigma_\Omega$
contains $(b,v)$ for every $v\perp T_bN$.
By Lemma~\ref{lem:equality}, each $(b,v)$ as above belongs to
$\Sigma_{\ol u}$. Hence
$
\ol u(z)\geq\sup_{v\perp T_bN}\langle v,\exp_b^{-1}(z)\rangle,
$
which is infinite unless $\exp_b^{-1}(z)\in T_bN$, i.e., $z\in N$.
\end{proof}

\subsection{The symmetric case}\label{sec:symcase}
Every symmetric Cartan--Hadamard manifold $N$ is isometric to
a complete totally geodesic submanifold of a symmetric space $\widehat N$
of complex type \cite{helgason2001}. We recall the construction,
since the position of the tangent spaces in this embedding will be
useful in the case of equality.

For each irreducible factor $G_0/K_0$ of noncompact type write
$\mathfrak g_0=\mathfrak k\oplus\mathfrak p$ for the Cartan
decomposition of its Lie algebra. Take the compact real form
$\mathfrak u=\mathfrak k\oplus i\mathfrak p$ of its complexification,
with the negative Killing form scaled to induce the given metric
on the factor. The subspace $\mathfrak p\subset i\mathfrak u$
is closed under triple brackets and has the original curvature
tensor $R(X,Y)Z=-[[X,Y],Z]$. Thus the Lie triple system theorem
gives the required embedding in $G/U$. Under the identification
of $i\mathfrak u$ with $\mathfrak u$, the tangent space of $N$
on this factor corresponds to $i\mathfrak p$, and
$[i\mathfrak p,i\mathfrak p]\subset\mathfrak k=(i\mathfrak p)^\perp$.
Take the product of these embeddings and the identity on the
Euclidean factor. Since the bracket is preserved by parallel
translation and $N$ is totally geodesic, at every $y\in N$ we have
$$
[X_1,X_2]\perp T_yN,\qquad
\Rm^N_y(X_1\wedge X_2,X_1\wedge X_2)=-|[X_1,X_2]|^2
$$
for all $X_1,X_2\in T_yN$, with the bracket computed in $\widehat N$.
We use this embedding even when $N$ itself is of complex type.

\begin{proposition}\label{prop:product}
Let $M$ be a Cartan--Hadamard manifold of nonpositive cosectional
curvature, and $N$ be a symmetric Cartan--Hadamard manifold.
Then  \eqref{eq:tcc} holds for every
convex hypersurface $\Gamma$ in
$M\times N$, with equality only if $K\equiv0$ on $\Omega$.
\end{proposition}
\begin{proof}
Embed $N$ in $\widehat N$ as above. We may assume that $N$ has a
non-Euclidean factor, since otherwise the result follows from
Theorem~\ref{thm:criterion}. Thus $M\times N$ is a complete totally
geodesic submanifold of $M\times\widehat N$ of positive codimension.
Take the Gaussian form of Lemma~\ref{lem:productform} on
$T(M\times\widehat N)$. Applying Theorem~\ref{thm:reduction} to $\Omega$
in $M\times\widehat N$ and then Lemma~\ref{lem:descent} gives the desired
inequality in $M\times N$.

Suppose now that equality holds. Fix an interior point $p=(x,y)$
of $\Omega$ in $M\times N$, and let $v=(0,w)$ be any vector
normal to $M\times N$ at $p$. By Lemma~\ref{lem:conormal},
$\ol u=0$ on $\Omega$ and $\ol u=+\infty$ off $M\times N$.
Thus over a neighborhood of $p$ the graph $\Sigma_{\ol u}$
is precisely the normal bundle of $M\times N$. Indeed every
normal vector is a subgradient, and testing in both directions
along geodesics in $M\times N$ excludes all other vectors.

Consequently $0\leq\Theta(V,W+tV)\leq f(s)\det(W+tV)$
on this part of the normal bundle, for all $t\geq0$, first almost everywhere by
Lemmas~\ref{lem:productform} and~\ref{lem:hypcontraction} and
then everywhere by continuity. At $(p,v)$ an oriented basis of
its tangent space has components $V$ equal to the orthogonal
projection onto $T_p(M\times N)$ and $W=I-V$, since $M\times N$
is totally geodesic and $V+W=I$. Set $m\coloneqq\dim(M\times N)$. Then
$\det(W+tV)=t^m$, and so
$$
0\leq P(t)\leq t^m,\qquad\text{where}\qquad
P(t)\coloneqq\frac{\Theta(V,I-V+tV)}{f(s)}.
$$

On the other hand, dividing the columns normal to $M\times N$ by $\lambda$ in an
adapted frame shows that
$$
P(t)=\lim_{\lambda\to\infty}
\frac{\detT\big(tV+\lambda(I-V)\big)}{\lambda^{n-m}},
$$
where $n=\dim(M\times\widehat N)$. Let $e_i=(a_i,X_i)$ be an orthonormal basis of
$T_p(M\times N)$. By Lemma~\ref{lem:productform}, $P(t)$ is obtained by applying
the operators in \eqref{eq:F} to the determinant of the restriction of
$tI-i\operatorname{ad}_w$ to $T_p(M\times N)$. So it is a monic polynomial of
degree $m$, whose coefficient of $t^{m-2}$ is
$$
\sum_{i<j}\Big(\Rm^M_x(a_i\wedge a_j,a_i\wedge a_j)
-\langle[X_i,X_j],w\rangle^2\Big).
$$
But $P(t)=t^m$, since $P$ vanishes to order $m$ at $t=0$ by the above
inequalities. So all terms of this sum vanish, since they are nonpositive.

Since $w$ was any vector normal to $N$, and $[X_i,X_j]$ is normal to $N$, it follows
that $[X_i,X_j]=0$. So the sectional curvatures of $M\times N$ at $p$, which
are given by $\Rm^M_x(a_i\wedge a_j,a_i\wedge a_j)-|[X_i,X_j]|^2$, vanish.
Hence $K\equiv0$ on $\Omega$ by continuity.
\end{proof}

Taking $M$ to be a point in Proposition~\ref{prop:product} gives
case (iv) of Theorem~\ref{thm:main}. The claim for products
follows from the same proposition, since products of
symmetric spaces are symmetric and the remaining factors have
nonpositive cosectional curvature. This completes the proof of
Theorem~\ref{thm:main}.

\section{A Sharp ABP Estimate}\label{sec:appendix}

In this section we prove a sharp
version of the ABP estimate
\cite{gilbarg-trudinger2001}*{Sec.~9.1} in Cartan--Hadamard
manifolds of dimension at most four, and in symmetric spaces of
complex type. The constant is the Euclidean one, and
no lower bound on the curvature is needed. Previous Riemannian
versions of this estimate, which use the map
$p\mapsto\exp_p(\nabla u(p))$, assume nonnegative sectional
curvature \cite{cabre1997}, conditions on the Hessian of the squared
distance function \cite{kim2004}, or a lower bound on the Ricci
curvature, on which the constant then depends
\cite{wang-zhang2013}. See the recent survey of Brendle
\cite{brendle2026}. Let $B^n(r)$ denote the ball of radius $r$
centered at the origin of $\R^n$, so that
$|B^n(r)|=|\S^{n-1}|r^n/n$.

\begin{theorem}\label{thm:abp}
Let $M^n$ be a Cartan--Hadamard manifold which has dimension
$n\leq4$, or is a symmetric space of complex type, $D\subset M$ be a bounded
open set, and $u\in\C^2(D)\cap\C(\ol D)$ with $u\geq0$ on
$\partial D$. Suppose that $u(o)=-m<0$ for some $o\in D$, and set
$R\coloneqq\sup_Dd_o$, where $d_o$ is the distance from $o$. Then
\begin{equation}\label{eq:abp}
\big|B^n(m/R)\big|\leq\int_A\det\nabla^2u,
\end{equation}
where $A$ is the set of points of $D$ where $u<0$,
$\nabla^2u\geq0$, and $|\nabla u|<m/R$.
\end{theorem}

In $\R^n$, \eqref{eq:abp} follows from the classical argument,
since the image of $\nabla u$ on $A$ contains $B^n(m/R)$.
Equality holds when $D=B^n(R)$, $o$ is the origin, and
$u(x)\coloneqq\sqrt{|x|^2+\delta^2}-\sqrt{R^2+\delta^2}$ for some
$\delta>0$, since then $\nabla u$ maps $A$ diffeomorphically onto
$B^n(m/R)$. So the constant in \eqref{eq:abp} is sharp. The proof
below applies equally when $u$ is only $\C^{1,1}$ on $D$, with
$\nabla^2u$ defined almost everywhere.

For the proofs of Theorem~\ref{thm:abp} and
Corollary~\ref{cor:isoperimetric}, we fix the forms $\Theta$ as
follows. For $a>0$ and $0<\gamma\leq1/2$, let
$
f(s)\coloneqq c\,(1-2s/a^2)_+^\gamma
$
be the weights of Section~\ref{sec:four}, where $c>0$ is
determined by \eqref{eq:normalization}. So $f(s)$ vanishes
for $|v|\geq a$, and $c\to1/|B^n(a)|$ as $\gamma\to0$, by
\eqref{eq:normalization} and monotone convergence.
For $n\leq4$ take the form \eqref{eq:Theta}. The hypotheses of
Theorem~\ref{thm:reduction} were verified for these weights in
dimension four in Section~\ref{sec:four}. The same proof applies
in lower dimensions, where the last term of \eqref{eq:Pfour}
is absent and
Lemma~\ref{lem:contraction} applies to every $V$.

For a symmetric space $M$ of complex type, take the form
$f(s)\Psi$ of Section~\ref{sec:symmetric}. The hypotheses of
Theorem~\ref{thm:reduction} then hold by
Lemma~\ref{lem:productform}, applied with first factor a point.

\begin{proof}[Proof of Theorem~\textup{\ref{thm:abp}}]
Let $\Theta$ be as above with $a\coloneqq m/R$.
Take $h=u$ on $\ol D$ in \eqref{eq:budget}, using an
auxiliary ball $B_{R'}(o)$ with $R'>R$. Let
$(p,v)\in\Sigma_u$ with $|v|<a$. Then \eqref{eq:support} holds for all $q\in\ol D$.
Taking $q=o$ yields $u(p)\leq-m+|v|R<0$. So $p\in D$, since $u\geq0$
on $\partial D$. Hence $v=\nabla u(p)$, and $\nabla^2u(p)\geq0$.
Thus the part of $\Sigma_u$ where $|v|<a$ lies in the graph of
$\nabla u$ over $A$. At almost every point of this part the two
tangent spaces coincide, with the same orientation since
$I+\nabla^2u>0$ on $A$. As $f(s)=0$ for $|v|\geq a$,
\eqref{eq:budget} gives
$$
1\leq\int_A f\big(|\nabla u|^2/2\big)\det\nabla^2u
\leq c\int_A\det\nabla^2u.
$$
Letting $\gamma\to0$ proves \eqref{eq:abp}.
\end{proof}

Applying \eqref{eq:budget} to a solution of a Neumann problem,
as in Cabr\'e's proof \cite{cabre2008}, yields the
Cartan--Hadamard conjecture for
the manifolds of Theorem~\ref{thm:abp}, without going through the total curvature
inequality \eqref{eq:tcc}. For $n=2$, $3$, and $4$ the conjecture
was first established by Weil \cite{weil1926}, Kleiner
\cite{kleiner1992}, and Croke \cite{croke1984} respectively. 

\begin{corollary}\label{cor:isoperimetric}
Let $M^n$ be as in Theorem~\ref{thm:abp}, and $D\subset M$ be a
bounded connected open set with smooth boundary. Then
$$
|\partial D|^n\geq n^{n-1}|\S^{n-1}|\,|D|^{n-1},
$$
with equality if and only if $D$ is isometric to a ball in
$\R^n$.
\end{corollary}

\begin{proof}
We follow Cabr\'e's proof in $\R^n$ \cite{cabre2008}. Let $u$ be a
solution of the Neumann problem $\Delta u=|\partial D|/|D|$ on $D$ with
$\partial_\nu u=1$ on $\partial D$, where $\nu$ is the outward
normal, and $\min_{\ol D}u=0$. Then $u(o)=0$ for some
$o\in D$, since $\partial_\nu u>0$.

Apply \eqref{eq:budget} with $h=u$ on $\ol D$ and the
forms $\Theta$ above with $a=1$.
If $(p,v)\in\Sigma_u$ and $p\in\partial D$, take
$q=\exp_p(-t\nu(p))\in D$ for small $t>0$ in the support
inequality. Dividing by $t$ and letting $t\to0$ gives
$
-1=-\partial_\nu u(p)\geq-\langle v,\nu(p)\rangle.
$
Thus every $(p,v)\in\Sigma_u$ with $|v|<1$ lies over $D$, where
$v=\nabla u(p)$ and $\nabla^2u(p)\geq0$ by the support inequality.
So the part of $\Sigma_u$ where $|v|<1$ lies in the graph of
$\nabla u$ over the set $A$ of points in $D$ where
$\nabla^2u\geq0$ and $|\nabla u|\leq1$, with the same orientation
almost everywhere. Set $c\coloneqq|\partial D|/(n|D|)$.
Letting $\gamma\to0$ and using
$\det\nabla^2u\leq(\Delta u/n)^n=c^n$ on $A$, we obtain
$$
|B^n(1)|\leq\int_A\det\nabla^2u\leq|A|\,c^n
\leq|D|\,c^n,
$$
which is the desired inequality.
Suppose that equality holds. Then $A$ has full measure in $D$,
and $\nabla^2u=cI$ on $A$. So, since $A$ is closed in $D$,
$A=D$. Let $\gamma$ be a unit speed geodesic in $D$ with
$\gamma(0)=o$. Then $\nabla u(\gamma(t))-ct\gamma'(t)$ is parallel,
and vanishes at $t=0$. So $\nabla u=c\nabla(d_o^2/2)$ along
$\gamma$. Let $B_r(o)$ be the largest ball in $D$ centered
at $o$, and
$q\in\partial D$ with $d_o(q)=r$. Then $\nu=\nabla d_o$ at $q$,
and so $1=\partial_\nu u(q)=cr$. If $D\neq B_r(o)$, then, since
$D$ is connected, some point of $\partial B_r(o)$ lies in
$D$. Thus some radial geodesic from $o$ continues in $D$
beyond $\partial B_r(o)$, where $|\nabla u|=cd_o>1$, which is not
possible. Thus
$D=B_r(o)$, and $\nabla^2(d_o^2/2)=I$ on $D$. Hence the
Jacobi fields along the geodesics from $o$ which vanish at $o$ are
linear, i.e., $\exp_o$ is an isometry from the ball of radius $r$
in $T_oM$ onto $D$. Conversely, equality holds when $D$
is isometric to a ball in $\R^n$.
\end{proof}

\begin{note}\label{note:abp}
The estimate \eqref{eq:abp}, in a
Cartan--Hadamard manifold $M$, also
implies \eqref{eq:tcc} in $M$. Indeed, let $o\in\Omega$, and
$\delta>0$. Apply \eqref{eq:abp}, in
its $\C^{1,1}$ version, to $u\coloneqq d_\Omega^2/(2\epsilon)-\delta$
on $D\coloneqq\{d_\Omega<\sqrt{2\epsilon\delta}\}$. Then $m=\delta$,
and $R$ converges to $R_0\coloneqq\max_\Omega d_o$ as $\epsilon\to0$.
On $\Gamma_t\coloneqq d_\Omega^{-1}(t)$ we have $|\nabla u|=t/\epsilon$
and $\det\nabla^2u=t^{n-1}GK/\epsilon^n$, where $GK$ is the
Gauss--Kronecker curvature of $\Gamma_t$. So, by the coarea formula
and the substitution $t=\epsilon r$, the right hand side of
\eqref{eq:abp} converges to $\G(\Omega)(\delta/R_0)^n/n$, which
yields \eqref{eq:tcc}. So \eqref{eq:abp} in all Cartan--Hadamard
manifolds of dimension $n\geq5$ would imply \eqref{eq:tcc}, which
remains open.
\end{note}

\appendix

\section{The ABP Estimate via Holomorphic Functions}\label{sec:holomorphic}

Here we give another proof of the sharp ABP estimate
\eqref{eq:abp} in symmetric spaces of complex type,
via holomorphic extensions of eigenfunctions of the
Laplacian on compact Lie groups.
This also yields another proof of \eqref{eq:tcc} in
symmetric Cartan--Hadamard manifolds.
Indeed, every such manifold is a totally geodesic
submanifold of a symmetric space $M^n$ of complex type
(Section~\ref{sec:symcase}).
So, by Lemma~\ref{lem:descent}, it suffices to show that
$\G(\Omega)\geq|\S^{n-1}|$ for compact convex sets
$\Omega\subset M$, which follows from \eqref{eq:abp}
as described in Note~\ref{note:abp}.

Let $M^n$ be a symmetric space of complex type.
As in Section~\ref{sec:complextype}, $M=G/U$, where $U$ is
a compact Lie group and $G$ is its complexification.
Here, for each Euclidean factor $\R$ of $M$, we include
a factor $\S^1$ in $U$, and a factor
$\CC^*\coloneqq\CC\setminus\{0\}$ in $G$,
since $\CC^*/\S^1$ is isometric to $\R$
via $z\mapsto\log|z|$.
Let $\pi_G\colon G\to M$ be the quotient map.
By Lemma~\ref{lem:productform}, a smooth function $u$ on $M$ is
$\Theta$-convex if and only if
$\nabla^2u-i\operatorname{ad}_{\nabla u}>0$, which means that
$u\circ\pi_G$ is strictly plurisubharmonic on $G$. This suggests
replacing the envelopes of Section~\ref{sec:envelope} by functions
constructed from holomorphic functions on $G$.

Let $D$, $u$, $o$, $m$, and $R$ be as in Theorem~\ref{thm:abp}, where $u$ may
be only $\C^{1,1}$ on $D$, and fix $0<a<m/R$. Give $U$ the bi-invariant metric
induced by the inner product on $\mathfrak u$. For each integer
$k\geq1$, let $\mathcal H_k$ be the space spanned by the
eigenfunctions of $-\Delta$ on $U$ with eigenvalues at most
$k^2a^2$. By the Peter--Weyl theorem
\cite{brocker-tomdieck1985}*{Chap.~III},
these functions are matrix
coefficients of finite dimensional representations of $U$, and thus extend
holomorphically to $G$. For $\varphi\in\mathcal H_k$ set
$$
|\varphi|_k^2\coloneqq
\int_{\pi_G^{-1}(D)}|\varphi|^2e^{-2k\,u\circ\pi_G},
$$
with respect to the product of the volumes of $M$ and $U$. Let
$\varphi_j$ be an orthonormal basis of $\mathcal H_k$, and for
$p=\pi_G(g)$ set
$$
b_k(p)\coloneqq\sum_j|\varphi_j(g)|^2
=\max_{|\varphi|_k=1}|\varphi(g)|^2,
\qquad
\mu_k(p)\coloneqq(2\pi/k)^n\,e^{-2ku(p)}\,b_k(p).
$$
These are well defined, since right translations by $U$ preserve
$|\cdot|_k$. By Weyl's law \cite{chavel1984},
\begin{equation}\label{eq:weyl}
\int_D\mu_k=(2\pi/k)^n\,\frac{\dim\mathcal H_k}{|U|}
\longrightarrow|B^n(a)|,
\end{equation}
as $k\to\infty$. On the other hand, $\mu_k$ is controlled by the Hessian of $u$:

\begin{lemma}\label{lem:bergman}
The functions $\mu_k$ are uniformly bounded on compact subsets of $D$,
and at almost every point of $D$, $\limsup_{k\to\infty}\mu_k$ is at most
$\det\nabla^2u$ if $\nabla^2u\geq0$, and is zero otherwise.
\end{lemma}
\begin{proof}
Let $u$ be twice differentiable at $p=\pi_G(g)$, and $e_j$ be an
orthonormal basis of $\mathfrak u$ such that $g_*e_j$ are
eigenvectors of $\nabla^2u(p)$, with eigenvalues $\lambda_j$. In the
holomorphic coordinates
$z\mapsto g\exp(i\sum_jz_je_j)$ of $G$ the volume density
is $1$ at the origin. Let $z_j=\rho_je^{i\theta_j}/\sqrt k$, and
average $u\circ\pi_G$ over the angles $\theta_j$, with the radii
$\rho_j$ fixed. On the $j$th axis
$\pi_G$ is given by $\exp_p(\re(z_j)g_*e_j)$, and the linear and
mixed terms in the Taylor expansion of $u\circ\pi_G$ have average zero.
So the average of $u\circ\pi_G$ is
$u(p)+\sum_j\lambda_j\rho_j^2/(4k)+o(1/k)$, uniformly for bounded
$\rho_j$.

Choose $\varphi$ with $|\varphi|_k=1$ and $|\varphi(g)|^2=b_k(p)$.
Since $\log|\varphi|^2$ is plurisubharmonic, its average is at least
$\log b_k(p)$. So Jensen's inequality
shows that the average of $|\varphi|^2e^{-2k\,u\circ\pi_G}$ is at least
$b_k(p)e^{-2ku(p)}$ times
$\exp(-\sum_j\lambda_j\rho_j^2/2+o(1))$.
Integrating over $\rho_j<r$ yields
$$
1\geq(1+o(1))\,\mu_k(p)
\prod_{j=1}^n\int_0^re^{-\lambda_j\rho^2/2}\rho\,d\rho.
$$
Letting $k\to\infty$ and then $r\to\infty$ proves the second claim,
since the last integral converges to $1/\lambda_j$ if $\lambda_j>0$, and
to $\infty$ if $\lambda_j\leq0$. For the first claim take $r=1$, and note
that $u$ is $\C^{1,1}$ on compact subsets of $D$. So the error in the first
order Taylor expansion of $u\circ\pi_G$ is at most a uniform constant times
$|z|^2\leq n/k$, and the average of
$u\circ\pi_G$ is at most $u(p)+C/k$ for a uniform constant $C$.
\end{proof}

The next observation shows that the mass of $\mu_k$ concentrates where
$|\nabla u|\leq a$.

\begin{lemma}\label{lem:bergmangrowth}
For all $p$, $q\in M$, $b_k(p)\leq e^{2ka\dist(p,q)}b_k(q)$.
\end{lemma}
\begin{proof}
For $X\in\mathfrak u$, let $R_X\varphi$ be the derivative of
$\varphi(g\exp(tX))$ at $t=0$. Then $R_X$ is skew adjoint on
$\mathcal H_k$, and $\sum_jR_{e_j}^2$ is the Laplacian of $U$, for
any orthonormal basis $e_j$ of $\mathfrak u$. So
$\sum_j|R_{e_j}\varphi|_k^2\leq k^2a^2|\varphi|_k^2$. In particular,
if $|X|=1$, then $R_X$ has norm at most $ka$. By analytic
continuation $\varphi(g\exp(itX))=(e^{itR_X}\varphi)(g)$, and
$e^{itR_X}$ has norm at most $e^{ka|t|}$. This completes the proof,
since $t\mapsto\pi_G(g\exp(itX))$ is a unit speed geodesic.
\end{proof}

By Lemma~\ref{lem:bergmangrowth}, for all $p$, $q\in D$,
$
\mu_k(p)\leq e^{-2k(u(p)-u(q)-a\dist(p,q))}\,\mu_k(q).
$
Set $\delta\coloneqq(m-aR)/2$. If $u(p)>-\delta$, then taking $q=o$ yields
$\mu_k(p)\leq e^{-2k\delta}\mu_k(o)$, since $u(o)=-m$ and $\dist(p,o)\leq R$. So
the integral of $\mu_k$ over $\{u>-\delta\}$ tends to zero as $k\to\infty$. On
the other hand, $\{u\leq-\delta\}$ is a compact subset of $D$, since $u\geq0$ on
$\partial D$. So $\mu_k$ are uniformly bounded there.
Furthermore, if $|\nabla u(p)|>a$, then $u(p)-u(q)>a\dist(p,q)$ for some $q\in D$
near $p$, and so $\mu_k(p)\to0$. Thus, by \eqref{eq:weyl}, Lemma~\ref{lem:bergman}, and Fatou's lemma,
$$
|B^n(a)|\leq\int_{A_a}\det\nabla^2u,
$$
where $A_a$ is the set of points of $D$ where $u<0$, $\nabla^2u\geq0$, and
$|\nabla u|\leq a$. Letting $a\to m/R$ yields \eqref{eq:abp}, as desired.

\section*{Acknowledgement}
We thank Joel Spruck for helpful comments.
This paper was prepared with the assistance of ChatGPT (OpenAI) and
Claude (Anthropic). These tools were used to develop and check
arguments, search the literature, and draft and edit the text. The
authors have verified all AI-assisted content and take full
responsibility for the final manuscript.

\bibliography{references}

\end{document}